\documentclass[11pt,reqno]{amsart}
\usepackage{amsfonts, amssymb, amscd}
\usepackage{amsmath}
\usepackage{amssymb}
\usepackage{amsrefs}
\usepackage{mathrsfs}
\usepackage{tikz}
\usepackage{tikz-cd}
\usepackage{verbatim}
\usepackage{xcolor}
\usepackage{graphicx}
\usepackage[all]{xy}
\usepackage{subfiles}
\usepackage[toc, page]{appendix}
\usepackage[colorlinks, linkcolor=blue, citecolor=blue, urlcolor=blue]{hyperref}
\usepackage{float}
\usepackage[colorinlistoftodos]{todonotes}
\usepackage{xfrac} 

\def\C {{\mathbb C}}
\def\CC {{\mathbb C}}
\def\R {{\mathbb R}}
\def\Z {{\mathbb Z}}
\def\PP {{\mathbb P}}

\newcommand{\norm}[1]{\left \lVert #1 \right \rVert}
\let\wtd=\triangledown

\allowdisplaybreaks[3]

\usetikzlibrary{arrows.meta,decorations.markings}

\tikzset{midarrow/.style=
          {decoration={markings,mark= at position .67 with
                       {\arrow[scale=1.2]{#1}},},
           postaction={decorate}}}
\def\vC#1{\vcenter{\hbox{\hss#1\hss}}}

\let\scS=\scriptsize
\let\fnS=\footnotesize
\let\Tw=\widetilde

\let\Ht=\widehat
\def\coeq{\mathrel{:\mkern-1mu=}}
\def\IP{\mathbb{P}}
\def\pM#1{\!\left(\mkern-2mu\begin{smallmatrix}#1\end{smallmatrix}
                   \mkern-2mu\right)\!}
\definecolor{Rouge}  {rgb} {0.75,0.00,0.33} 

\def\MR{\mathcal{R}} 
\def\CS{\mathbb{C}^*} 
\def\Hom{\mathop{{\rm Hom}}} 
\def\T{\mathord{\mathbb{T}}} 

\theoremstyle{definition}

\newtheorem{theorem}{Theorem}[section]
\newtheorem{lemma}[theorem]{Lemma}
\newtheorem{proposition}[theorem]{Proposition}
\newtheorem{definition}[theorem]{Definition}
\newtheorem{notation}[theorem]{Notation}
\newtheorem{example}[theorem]{Example}
\newtheorem{corollary}[theorem]{Corollary}
\newtheorem{remark}[theorem]{Remark}

\numberwithin{equation}{section}

\def\IC{\mathbb{C}}
\def\IR{\mathbb{R}}

\newcommand{\Note}[1]{{\color{red}#1}}

\def\1{\mathbf 1}
\def\0{\mathbf 0}

\newcommand{\dashmapsto}{\mathrel{\mapstochar\dashrightarrow}}

\begin{document}

\title[On topological toric surfaces]{On the classification of topological toric surfaces and almost complex structures}

\begin{abstract}
Motivated by the transpolar construction in combinatorial mirror symmetry proposed by Berglund and H\"ubsch, we study several questions related to topological toric surfaces. 
\end{abstract}

\author{Amin Gholampour}
\address{Department of Mathematics\\
University of Maryland\\
College Park, MD 20742, USA} \email{amingh@umd.edu}

\author{Zengrui Han}
\address{Department of Mathematics\\
University of Maryland\\
College Park, MD 20742, USA} \email{zhan223@umd.edu}

\author{Tristan H\"ubsch}
\address{Department of Physics \& Astronomy\\
Howard University\\
Washington, DC 20059, USA} \email{thubsch@howard.edu}

\maketitle
\tableofcontents

\section{Introduction}
We consider (compact) {\em topological toric manifolds\/} (TTMs)~\cite{Ishida:2013Top}: closed, smooth, real $2n$-dimensional manifolds with an effective smooth action of $(\IC^*)^n$ having an open dense orbit, which are covered by finitely many invariant open subsets each equivariantly diffeomorphic to a direct sum of complex one-dimensional smooth representation spaces of $(\IC^*)^n$.
TTMs may be regarded as a special case of {\em unitary toric manifolds\/} (UTMs)~\cites{Masuda:1999Uni, Masuda:2000Fro, Hattori:2003The} where only the compact torus effective smooth action $T=(S^1\subset\IC^*)^n$ with a fixed point is specified, effectively forgetting the ``radial'' ($\IC^*/S^1\approx\IR_+$) action, but with an additional orientation datum called {\em winding number\/}:
$w(p)=\pm1$ is the relative sign between the two orientations of the tangent space at $p\in M^T$, one defined by the orientation of the underlying manifold, $M$, the other by its {\em unitary\/} (weakly almost complex) structure, i.e., the complex structure on its stable tangent bundle, $T_M\oplus\underline{\IR}^{2k}$, where the second summand is a trivial bundle for some $k$.
So-called {\em\/multifans\/} inherently include this orientation datum and correspond to UTMs (possibly TTMs) in which the transposition (``BHK'') mirrors/duals~\cites{Berglund:1991pp, Borisov:2010di} of Calabi--Yau hypersurfaces in non-Fano toric varieties may be embedded as hypersurfaces~\cites{Berglund:2016nvh, Berglund:2022dgb, Berglund:2024zuz}. 
Here we explore such topological toric manifolds of real dimension four that we refer to as topological toric surfaces and their almost complex structures.

We briefly explain the organization of the paper. Section~2 recalls basic knowledge about the topological fan and topological toric manifolds. In Section~3 we give a criterion for a homomorphism of dense tori to extend to a smooth equivariant map and introduce generalized blow-ups and blow-downs. We use these operations in Section~4 to reduce the $v$-fan of any topological toric surface to the standard fan of $\mathbb{CP}^2$, up to a change of lattice basis. For a suitable choice of the $b$-fan, we obtain such a reduction on the full topological fan. For a prescribed nice fan, we obtain the same conclusion by allowing regular deformations between modifications. In Section~5, we prove that a topological toric surface admits an almost complex structure compatible with its canonical orientation if and only if the number of fixed points with $w(p)=-1$ is even. Finally, in Section~6 we define transpolar pairs of topological toric surfaces and show that transpolar duality interchanges the Chern numbers $c_1^2$ and $c_2$ of the stable complex structures determined by their omniorientations.

\subsection{Acknowledgments}
The authors would like to thank Professor Mikiya Masuda for introducing us to TTMs and clarifying their geometry. TH is grateful to the Department of Mathematics, University of Maryland, College Park, and the Physics Department of the Faculty of Natural Sciences of the University of Novi Sad, Serbia, for the recurring hospitality and resources.

\section{Preliminaries on topological toric manifolds}

A topological toric manifold (TTM for short) is constructed similarly to a smooth toric variety by using a combinatorial object that is called a topological fan.
Here we briefly review the construction (see  \cite{Ishida:2013Top} for more details).

\subsection{Smooth characters and the ring $\mathcal{R}$}

Let $S$ be the ring of $2\times 2$ matrices of the form $\begin{bmatrix}
     b &0\\
     c &v
 \end{bmatrix}$ where $b,c\in \R,v\in \Z$.
Denote the set $\C\times \Z$  by $\MR$. We define a ring structure on $\MR$ via the bijection $\MR\to S$ sending $\mu=(b+\sqrt{-1}c,v)$ to $\begin{bmatrix}
     b &0\\
     c &v
 \end{bmatrix}$, i.e. 
 \begin{align*}
  \mu_1+\mu_2&:=((b_1+b_2)+\sqrt{-1}(c_1+c_2),v_1+v_2)\\  
  \mu_1\mu_2&:=(b_1b_2+\sqrt{-1}(c_1b_2+v_1c_2),v_1v_2).
 \end{align*}
 for $\mu_i=(b_i+\sqrt{-1}c_i,v_i),i=1,2$.
 For $g\in \C^*, \mu=(b+\sqrt{-1}c,v)\in \MR$, define 
 \[
 g^\mu:=|g|^{b+\sqrt{-1}c}(\frac{g}{|g|})^v,
 \]
then $(g^{\mu_1})^{\mu_2}=g^{\mu_2\mu_1}$. The identity element $\1:=(1,1)$ of $\MR$ corresponds to the identity matrix in $S$. For our later use we also denote $\overline{\1} :=(1,-1)$.

For $\alpha=(\alpha^1,\dots,\alpha^n)\in \MR^n$ and $\beta=(\beta^1,\dots,\beta^n)\in \MR^n$, define a smooth character $\chi^\alpha\in \Hom(\C^{*n},\C^*)$ and a smooth cocharacter $\lambda_\beta\in \Hom(\C^*,\C^{*n})$ via
 \[
 \chi^\alpha(g_1,\dots,g_n):=\prod_{k=1}^n g_k^{\alpha^k},  \qquad\lambda_\beta(g):=(g^{\beta^1},\dots,g^{\beta^n}).
 \]
We denote by $V(\chi^\alpha)$ the 1-dimensional complex representation of $\T:=\C^{*n}$ corresponding to the character $\chi^\alpha$. There is a bracket operation on $\MR^n$ defined by 
 \[
 \langle \alpha,\beta\rangle:=\sum_{k=1}^n \alpha^k\beta^k\in \MR.
 \]
Then $\chi^\alpha(\lambda_\beta(g))=g^{\langle\alpha,\beta\rangle}$ for every $g\in\C^*$.
 Notice that in general $\langle \alpha,\beta\rangle\neq \langle \beta,\alpha\rangle$ because the matrix product is not commutative. For $\{\alpha_i\}_{i=1}^{n}$ and $\{\beta_i\}_{i=1}^{n}$ with $\alpha_i,\beta_i\in \MR^n$,  \begin{equation} 
\begin{split}
&(\bigoplus_{i=1}^n\chi^{\alpha_i})(g_1,\dots,g_n):=(\chi^{\alpha_1}(g_1,\dots,g_n),\dots, \chi^{\alpha_n}(g_1,\dots,g_n))\\
&(\prod_{i=1}^n\lambda_{\beta_i})(g_1,\dots,g_n):=\prod_{i=1}^n\lambda_{\beta_i}(g_i).
\end{split}
\end{equation}    
define smooth homomorphisms of $\C^{*n}$.

The \emph{dual} of a set $\{\beta_{i}\}_{i=1}^{n}$ of $n$ elements in $\MR^{n}$ is by definition another family of $n$ elements $\{\alpha_i\}_{i=1}^{n}$  in $\MR^{n}$,  such that 
$$\langle \alpha_{i},\beta_{j}\rangle=\delta_{ij}\1\quad \text{for all $i,j$}.$$
If we write $\beta_i=(b_i+\sqrt{-1}c_i,v_i)$ and $\{b_i\}_{i=1}^n$ and $\{v_i\}_{i=1}^n$ are bases of $\R^n$ and $\Z^n$, respectively then $\{\beta_i\}_{i=1}^n$ has a dual $\{\alpha_i\}_{i=1}^n$. In this case, the two homomorphisms above are mutually inverse automorphisms of $\C^{*n}$, with
\[
    \left(\bigoplus_{i=1}^n\chi^{\alpha_i}\right)\circ
    \left(\prod_{i=1}^n\lambda_{\beta_i}\right)
    =\operatorname{id}_{\C^{*n}}.
\]

\subsection{Topological fans, nice fans, and regular deformations}

An \emph{abstract finite simplicial complex} $\Sigma$ is a set of non-empty subsets of a fixed finite set, such that for every set $I\in \Sigma$ and $J\subset I$, we have $J\in \Sigma$. The dimension of $I\in \Sigma$ is $|I|-1$. If $|I|\leq n$ for all $I\in \Sigma$ and there exists $I_{0}\in \Sigma$ such that $|I_{0}|=n$, then $\Sigma$ is said to be dimension $n-1$. An \emph{augmented} abstract finite simplicial complex $\Sigma$ of dimension $n-1$ is a set $\Sigma'\bigcup \{\varnothing\}$, where $\Sigma'$ is an abstract finite simplicial complex of dimension $n-1$.
For $i\in \mathbb N$, denote by $\Sigma^{(i)}$ the set of elements $I\in \Sigma$, such that $|I|=i$. In particular, we denote the vertex set by $\Sigma^{(1)}$.

Let $\Sigma$ be an augmented abstract finite simplicial complex of dimension $n-1$ and let 
\[
\beta\colon \Sigma^{(1)} \to \MR^n=\C^n \times \Z^n
\]
where $\Sigma^{(1)}$ denotes the vertex set of $\Sigma$.  We abbreviate an element $\{i\}\in\Sigma^{(1)}$ as $i$ and $\beta(\{i\})$ as $\beta_i$ and express $\beta_i=(b_i+\sqrt{-1}c_i,v_i)\in\C^n\times Z^n$. Denote the cone spanned by $b_{i},i\in I$ by $\angle b_{I}$. Then the pair $\Delta = (\Sigma,\beta)$ is called a \emph{(simplicial) topological fan} of dimension $n$ if the following are satisfied.
\begin{enumerate}
\item  $b_i$'s for $i\in I$ are linearly independent whenever $I\in \Sigma$, and $\angle b_I\cap \angle b_J=\angle b_{I\cap J}$ for any $I,J\in \Sigma$. In short, the collection of cones $\angle b_I$ for all $I\in \Sigma$ is an ordinary simplicial fan although $b_i$'s are not necessarily in $\Z^n$. We denote the fan consisting of cones $\angle b_I$ by $\Delta_b$ and call it the \textit{b-fan} of $\Delta$.
\item Each $v_i$ is primitive and $v_i$'s for $i\in I$ are linearly independent (over $\R$) whenever $I\in \Sigma$. We denote the ``fan''\footnote{It is not a fan in the usual sense.} consisting of cones $\angle v_I$ by $\Delta_v$ and call it the \textit{v-fan} of $\Delta$.
\end{enumerate}     
A topological fan $\Delta$ of dimension $n$ is \emph{complete} if $\bigcup_{I\in \Sigma}\angle b_I=\R^n$ and \emph{non-singular} if the $v_i$'s for $i\in I$ form a part of a $\Z$-basis of $\Z^n$ whenever $I\in\Sigma$.

Following \cite{Yu:2011On-}, we call a complete nonsingular topological fan $\Delta = (\Sigma,\beta)$ with $\beta_i = (b_i + \sqrt{-1}c_i,v_i)$ \textit{nice}, if
\begin{align*}
    c_i = 0,\quad b_i\in\Z^n,\quad b_i\equiv v_i\mod2,\quad\text{for every }i.
\end{align*}

Let $\Delta=(\Sigma,\beta)$ be a nonsingular complete topological fan of dimension $n$. We take the vertex set $\Sigma^{(1)}$ as $[m]=\{1,2,\dots,m\}$. By definition, for all $I\in \Sigma$ we must have $I\subset [m]$. For $I\subset [m]$, we set $I^{c}:=[m]\setminus I$ and \[U(I):=\{(z_1,\dots,z_m)\in \C^m\mid z_i\not=0 \ \text{for $\forall i\notin I$}\}=\C^{I}\times (\C^*)^{I^{c}}.\]
Note that $U(I)\cap U(J)=U(I\cap J)$ for any $I,J\in [m]$ and $U(I)\subset U(J)$ if and only if $I\subset J$.  We define 
\[
U(\Sigma):=\bigcup_{I\in \Sigma}U(I).
\]
Let 
\[
\lambda:\C^{*m}\to \C^{*n}
\]
be the homomorphism defined by
\[
\lambda(h_1,\dots,h_m):=\prod_{k=1}^m\lambda_{\beta_k}(h_k).
\]

It was shown in Lemma 4.1 of \cite{Ishida:2013Top} that
$\lambda$ is surjective and
\begin{equation*}\label{kerl}
\operatorname{Ker}\lambda=\{(h_1,\dots,h_m)\in \C^{*m}
\mid \prod_{k=1}^m h_k^{\langle \alpha,\beta_k\rangle}=1\quad \text{for any $\alpha\in \mathcal R^n$}\}.
\end{equation*}
 For any $I\in \Sigma^{(n)}$ the dual of the set $\{\beta_i\}_{i\in I}$ is denoted by $\{\alpha^I_i\}_{i\in I}$. We then have  
\begin{equation*} \label{aibk}
\operatorname{Ker} \lambda=\{(h_1,\dots,h_m)\in \C^{*m} \mid h_i\prod_{k\notin I}h_k^{\langle \alpha^I_i,\beta_k\rangle}=1\quad \text{for any $i\in I$}\}.
\end{equation*}
Define $$X(\Delta):=U(\Sigma
)/\operatorname{Ker} \lambda,\qquad U_I:=U(I)/\operatorname{Ker}\lambda.$$ 
In Lemmas 5.1 and 5.2 of \cite{Ishida:2013Top}, it is shown that
   $X(\Delta)$ is a smooth real manifold of dimension $2n$ with a smooth $\mathbb T=\C^{*n}\simeq \C^{*m}/\operatorname{Ker} \lambda$-action, whose equivariant local charts are the maps \begin{equation} \label{equ:UICI}\varphi_{I}:U_{I}\to \C^I= \bigoplus_{i\in I}V(\chi^{\alpha^{I}_{i}}) \qquad
[z_1,\dots,z_m]\mapsto (\prod_{k=1}^{m}z_{k}^{\langle \alpha^{I}_{i},\beta_{k}\rangle})_{i\in I} \end{equation} for all $I\in \Sigma^{(n)}$, and whose  transition functions are given by $$\varphi_{J}\varphi_{I}^{-1}:\varphi_{I}(U_{I}\cap U_{J})\to \varphi_{J}(U_I\cap U_{J}) 
\qquad (w_i)_{i\in I} \mapsto (\prod_{i\in I}w_{i}^{\langle \alpha^{J}_{j},\beta_{i}\rangle})_{j\in J}. $$ for all $I,J\in \Sigma^{(n)}$. In Section 3 of \cite{Ishida:2013Top}, it is proven that any topological toric manifold $X$, up to equivariant diffeomorphism, is of the form  $X(\Delta)$ for some complete nonsingular topological fan $\Delta$. In turn, each complete, nonsingular topological fan of dimension $n$ corresponds 1--1 to an omnioriented topological toric manifold of dimension $2n$~\cite{Ishida:2013Top}*{Theorem\:1.2}.

\subsection{Characteristic submanifolds and intersection data}\label{subsec-intersection-data}

Let $\Delta=(\Sigma,\beta)$ be a complete non-singular topological fan of dimension $n$, and put $X=X(\Delta)$.
For each $I\in \Sigma$, we call $$\gamma_{I}=[0^{I}\times 1^{I^c}]\in U_I:=U(I)/\operatorname{Ker} \lambda$$ the \emph{distinguished point corresponding to $I$}.  Its stabilizer is the subgroup $$\mathbb T_{I}:=(\C^*)^I\times 1^{\Sigma^{(1)}\backslash I})/\operatorname{Ker} \lambda< \mathbb T.$$We denote the $\mathbb T$-orbit  of $\gamma_I$ by $$\mathcal{O}(I):=\mathbb T \cdot \gamma_{I}=(0^{I}\times (\C^{*})^{I^c})/\operatorname{Ker}\lambda,$$
and its closure in $X(\Delta)$ by 
$$V(I):=\overline{\mathcal O(I)}=(0^{I}\times \C^{I^c})/\operatorname{Ker}\lambda.$$
The following statements are proven in \cite{Cui:2025Kly, Ishida:2013Top}.
\begin{enumerate}
        \item There is a bijective correspondence 
            \begin{align*}
            \Sigma &\longleftrightarrow \{\mathbb T\text{-orbits in } X(\Delta)\}\qquad 
            I \mapsto \mathcal O(I)
            \end{align*}
        \item $\forall\; J\in \Sigma
        ^{(j)}\quad  \dim_{\C}\mathcal O(J)=n-j$.
        \item $\displaystyle U_{I}=\bigcup_{J\leq I}\mathcal O(J).$
        \item $J\leq I \quad \Leftrightarrow\quad \mathcal O(I)\subset V(J)$, and in this case  $\displaystyle V(J)=\bigcup_{J\leq I}\mathcal O(I).$
    \end{enumerate}

For each $i\in[m]$, the orbit closure $X_i:=V(\{i\})$ is a closed smooth submanifold of real codimension two, called a \emph{characteristic submanifold}. We orient $X$ by the canonical orientation on its dense torus $(\C^*)^n$. The standard complex orientation in the $i$-th coordinate of $\C^m$ induces an orientation on the normal bundle of $X_i$. Together with the orientation of $X$, this determines an orientation on each $X_i$. These choices form the \emph{omniorientation} associated with $\Delta$; see \cite{Ishida:2013Top}*{\S\:6}. We write
\[
    D_i:=\mathrm{PD}[X_i]\in H^2(X;\Z).
\]
By \cite{Ishida:2013Top}*{Proposition 8.3}, these classes generate $H^*(X;\Z)$ as a ring, with Stanley-Reisner relations
\begin{align}
    \prod_{i\in I}D_i=0 \quad \text{for } I\subseteq[m],\ I\notin\Sigma,\\
    \sum_{i=1}^m\langle u,v_i\rangle D_i=0\quad
    \text{for }u\in\mathrm{Hom}(\Z^n,\Z).
\label{eq-intersection-ring-relations}
\end{align}
Here $\langle u,v_i\rangle$ denotes the usual lattice pairing.

Now suppose $n=2$, and label the rays counterclockwise in the $b$-fan. All indices below are understood modulo $m$. We use $D_iD_j$ to denote the intersection number $\langle D_i\smile D_j,[X]\rangle$, and put
\[
    a_i:=D_iD_{i+1},\qquad d_i:=D_i^2.
\]
The characteristic submanifolds $X_i$ and $X_{i+1}$ meet transversely at the fixed point corresponding to $\{i,i+1\}$. Comparing the local complex orientation with the orientation of the dense torus gives the intersection sign
$\mathrm{sgn}\bigl(\det(v_i,v_{i+1})\bigr)$. Since the $b$-rays are ordered counterclockwise, we obtain
\begin{equation}\label{eq-adjacent-intersection}
    a_i=\det(v_i,v_{i+1})\in\{\pm1\}.
\end{equation}
If $i\ne j$ and $i,j$ are not adjacent, then $X_i\cap X_j=\varnothing$, so $D_iD_j=0$.

Multiplying the linear relation in \eqref{eq-intersection-ring-relations} by $D_i$ and evaluating on $[X]$, we obtain
\[
    a_{i-1}\langle u,v_{i-1}\rangle+d_i\langle u,v_i\rangle
    +a_i\langle u,v_{i+1}\rangle=0
\]
for every $u\in\mathrm{Hom}(\Z^2,\Z)$. Therefore,
\begin{equation}\label{eq-surface-intersection-relation}
    a_{i-1}v_{i-1}+d_i v_i+a_i v_{i+1}=0,
    \qquad
    d_i=-\frac{\det(v_{i-1},v_{i+1})}
    {\det(v_{i-1},v_i)\det(v_i,v_{i+1})}.
\end{equation}
Thus the intersection matrix $Q_\Delta=(D_iD_j)_{1\leq i,j\leq m}$ has diagonal entries $d_i$, entries $a_i$ in positions $(i,i+1)$ and $(i+1,i)$, and zero in all other positions. This is the matrix on the generating set $D_1,\dots,D_m$; these classes satisfy the linear relations above and generate $H^2(X,\Z)$. The numbers $d_i$ and $a_i$ will be used to define the decorated cycles in Section~\ref{sec-classification}.

\section{Equivariant morphisms and generalized modifications}

The purpose of this section is twofold. First of all, we give a local and global criterion for a homomorphism of complex tori to extend to an equivariant smooth morphism between topological toric manifolds. Then we define a class of smooth morphisms between topological toric surfaces which we call generalized blow-ups.

\subsection{Extension criterion}

\begin{proposition}\label{prop-local-criterion}
    Let $\psi:(\CC^*)^m\rightarrow (\CC^*)^n$ be a smooth group morphism, which is naturally identified with an element $(A+\sqrt{-1}B,K)$ in $M_{n\times m}(\mathbb{C})\times M_{n\times m}(\mathbb{Z})$. Then $\psi$ extends to $\CC^m$ if and only if $B=0$ and $\frac{A+K}{2}$ and $\frac{A-K}{2}$ are in $M_{n\times m}(\Z_{\geq0})$. Moreover, when such an extension exists, it is given by
    \begin{align*}
        \psi_i(z)=\prod_{j=1}^m z_j^{P_{ij}}\overline{z_j}^{Q_{ij}}
    \end{align*}
    where $P_{ij}=\frac{A_{ij}+K_{ij}}{2}$ and $Q_{ij}=\frac{A_{ij}-K_{ij}}{2}$.
\end{proposition}
\begin{proof}
    The sufficiency follows immediately from the extension formula. For the necessity, in terms of coordinates we can write $\psi=(\psi_1, \dots, \psi_n)$ as
\begin{align*}
    \psi_i(z)&=\prod_{j=1}^m |z_j|^{A_{ij}}\cdot e^{\sqrt{-1}\sum_{j=1}^m B_{ij}\log|z_j|} \cdot \prod_{j=1}^m \left(\frac{z_j}{|z_j|}\right)^{K_{ij}}\\
    &=e^{\sqrt{-1}\sum_{j=1}^m B_{ij}\log|z_j|}\cdot \prod_{j=1}^m z_j^{\frac{A_{ij}+K_{ij}}{2}}\overline{z_j}^{\frac{A_{ij}-K_{ij}}{2}}
\end{align*}
from which it is clear that $\psi$ extends to $\CC^m$ if and only if $B=0$ and $\frac{A+K}{2}$ and $\frac{A-K}{2}$ are in $M_{n\times m}(\Z_{\geq0})$.
\end{proof}

Let $X$ and $Y$ be two TTMs of dimensions $m$ and $n$ associated to topological fans $\Delta_X=(\Sigma_X,\beta_X)$ and $\Delta_Y=(\Sigma_Y,\beta_Y)$ respectively. Denote the corresponding complex tori by $T_X\cong(\CC^*)^m$ and $T_Y\cong(\CC^*)^n$ respectively.

For a maximal cone $I\in \Sigma_X$, we denote the dual basis of $\{\beta_i\}_{i\in I}$ by $\{\alpha_i^I\}_{i\in I}$. Recall that the chart $U_I\cong\CC^m$ has coordinate functions whose restrictions to the dense torus are the characters $\{\chi^{\alpha_i^I}\}_{i\in I}$.

For $\alpha=(a+\sqrt{-1}c,u)\in\MR^m$, where $a,c\in\R^m$ and $u\in\Z^m$, we set
\[
    \overline{\alpha}:=(a-\sqrt{-1}c,-u).
\]
Then $\chi^{\overline{\alpha}}=\overline{\chi^\alpha}$, so $\overline{\alpha_i^I}$ corresponds to the complex conjugate of the $i$-th coordinate character on $U_I$.

We define the semigroup $S_I^{X}:=\sum_{i\in I}\Z_{\geq 0}\alpha_i^I + \sum_{i\in I}\Z_{\geq 0}\overline{\alpha_i^I}$. Similarly we define semigroup $S_J^{Y}$ for a maximal cone $J\in\Sigma_Y$.

\begin{theorem}\label{thm-smoothness-criterion}
    Let $\psi: T_X\rightarrow T_Y$ be a smooth group morphism. There exists a unique $\psi$-equivariant smooth map between TTMs $f:X\rightarrow Y$ which restricts to $\psi$ on the dense torus if and only if for every maximal cone $I$ in $\Sigma_X$, there exists a maximal cone $J\in \Sigma_Y$ such that $\psi^*(S_J^Y)\subseteq S_I^X$.
\end{theorem}
\begin{proof}
    First assume that such an extension $f$ exists. Let $I$ be an arbitrary maximal cone in $\Sigma_X$, and denote the corresponding torus fixed point by $p_I$. Let $J$ be a maximal cone in $\Sigma_Y$ such that the corresponding affine chart $U_J$ in $Y$ contains the image of $p_I$. 

    Let $\varphi_I:U_I\rightarrow\CC^I$ and $\varphi_J:U_J\rightarrow\CC^J$ be the corresponding coordinate charts. We first show that $f(U_I)\subseteq U_J$. For $r>0$, put
    \begin{align*}
        t_r:=\prod_{i\in I}\lambda_{\beta_i}(r)\in T_X.
    \end{align*}
    Since $\langle\alpha_i^I,\beta_k\rangle=\delta_{ik}\1$, we have
    \begin{align*}
        \varphi_I(t_r\cdot x)=r\varphi_I(x).
    \end{align*}
    Therefore $t_r\cdot x\rightarrow p_I$ as $r\rightarrow0^+$ for every $x\in U_I$. Since $U_J$ is an open neighborhood of $f(p_I)$, by the equivariance of $f$ we have
    \begin{align*}
        \psi(t_r)\cdot f(x)=f(t_r\cdot x)\in U_J
    \end{align*}
    for sufficiently small $r>0$. Now $U_J$ is $T_Y$-invariant, so $f(x)\in U_J$.

    Therefore
    \begin{align*}
        F:=\varphi_J\circ f\circ\varphi_I^{-1}:\CC^I\rightarrow\CC^J
    \end{align*}
    is a smooth map whose restriction to $(\CC^*)^I$ is a smooth group morphism to $(\CC^*)^J$. Now applying Proposition \ref{prop-local-criterion}, for each $j\in J$ we can write
    \begin{align*}
        F_j(w)=\prod_{i\in I}w_i^{p_{ij}}\overline{w_i}^{q_{ij}},
    \end{align*}
    where $p_{ij},q_{ij}\in\Z_{\geq 0}$. On the dense torus, the source and target coordinate functions are $\chi^{\alpha_i^I}$ and $\chi^{\alpha_j^J}$ respectively. So this identity gives
    \begin{align*}
        \psi^*(\alpha_j^J)
        =\sum_{i\in I}(p_{ij}\alpha_i^I+q_{ij}\overline{\alpha_i^I})
        \in S_I^X.
    \end{align*}
    Since pullback commutes with complex conjugation and $S_I^X$ is stable under conjugation, we also have
    \begin{align*}
        \psi^*(\overline{\alpha_j^J})
        =\overline{\psi^*(\alpha_j^J)}
        \in S_I^X.
    \end{align*}
    Hence $\psi^*(S_J^Y)\subseteq S_I^X$.

    \smallskip

    Now we look at the converse. Let $I$ be a maximal cone in $\Sigma_X$, we assume the inclusion $\psi^*(S_J^Y)\subseteq S_I^X$ for some maximal cone $J$ in $\Sigma_Y$. Then we can write
    \begin{align*}
        \psi^*(\alpha_j^J) = \sum_{i\in I}(p_{ij}\alpha_i^I + q_{ij}\overline{\alpha_i^I}),
    \end{align*}
    where $p_{ij},q_{ij}\in\Z_{\geq 0}$. Now in the affine chart on $X$ corresponding to $I$, we can define $f_{I,J}(w)_j = \prod_{i\in I}w_i^{p_{ij}}\overline{w_i}^{q_{ij}}$. These local morphisms glue to a global equivariant smooth map $f:X\rightarrow Y$.
\end{proof}

\subsection{Flattened cones}

If we assume that all $c_i$'s in the definition of $\beta$ are zero, i.e., $\beta_i=(b_i,v_i)$ where $b_i\in\R^m$ and $v_i\in\Z^m$, then there is a characterization similar to the one in standard toric geometry. In this case we can identify $\beta^i$ with the vector $(b_i,v_i)\in \R^{2m}$.

\smallskip

For each maximal cone $I\in\Sigma$, we can define another cone in $\R^{2m}$ spanned by
$\{\beta_i, \overline{\beta_i}: i\in I\}$, which is a $2k$-dimensional strongly convex polyhedral cone\footnote{It is easy to verify that these vectors are linearly independent.} in $\R^{2m}$ where $k$ is the dimension of $I$. We denote this cone by $C_I^{\mathrm{flat}}$.
\smallskip

We write $\alpha_i^I = (a_i^I, u_i^I)$ and $\overline{\alpha_i^I} = (a_i^I, -u_i^I)$, where $\{a_i^I\}$ and $\{u_i^I\}$ are the dual of $\{b_i\}$ and $\{v_i\}$, respectively. We define the lattice $\Lambda_I = \Z\langle \alpha_i^I, \overline{\alpha_i^I}:i\in I \rangle$. Then it is clear that $S_I = (C_I^{\mathrm{flat}})^{\vee}\cap\Lambda_I$. Therefore the condition in Theorem \ref{thm-smoothness-criterion} can be equivalently formulated as
\begin{align*}
    \psi(C_I^{\mathrm{flat}}) \subseteq C_J^{\mathrm{flat}}\text{ and }\psi^{\vee}(\Lambda_J) \subseteq \Lambda_I.
\end{align*}

\begin{example}
We consider the Example~\cite{Ishida:2013Top}*{\S\:5} (pp.\:20--21 of the arXiv version). We denote the corresponding TTM by $X$. If we remove the ray $\{3\}$ from the fan, we get a new TTM $Y$ which is just the usual $\CC\PP^2$.

In our notation
\begin{alignat*}9
  \beta_X^1&=(1,0,1,0),&\quad \beta_X^2&=(0,1,0,1),\\
  &&\beta_X^3&=(-1,0,-1,-2),&\quad \beta_X^4&=(-1,-1,-1,-1)\\
  \beta_Y^1&=(1,0,1,0),&\quad \beta_Y^2&=(0,1,0,1),&\quad 
                                   \beta_Y^4&=(-1,-1,-1,-1)
\end{alignat*}
The flatten of $\sigma_X=\{2,3\}$ is spanned by 
$$
(0,1,0,1),\quad (0,1,0,-1),\quad (-1,0,-1,-2),\quad (-1,0,1,2).
$$
The flatten of $\sigma_X=\{3,4\}$ is spanned by 
$$
(-1,0,-1,-2),\quad (-1,0,1,2),\quad (-1,-1,-1,-1),\quad (-1,-1,1,1).
$$
The flatten of $\sigma_Y=\{2,4\}$ is spanned by
$$
(0,1,0,1),\quad (0,1,0,-1),\quad (-1,-1,-1,-1),\quad (-1,-1,1,1).
$$

The first two cones are contained in the last one. Hence the identity morphism on the tori extends to a smooth morphism $X\rightarrow Y$.

\end{example}

\subsection{Generalized blow-ups and blow-downs}

Let $\Delta = (\Sigma,\beta)$ be a complete non-singular topological fan of dimension two. Write $\beta_j=(b_j+\sqrt{-1}c_j,v_j)$ and label the rays counterclockwise in the $b$-fan by $1, \dots, r$. The subscripts are understood modulo $r$.

\begin{definition}[Generalized blow-up]\label{D:Bo}
Fix a two-dimensional cone $I = \{i,i+1\}\in\Sigma$. Let $*$ be a new vertex, and replace $I$ by two cones $\{i,*\}$ and $\{*,i+1\}$. Choose signs $\epsilon_i,\epsilon_{i+1}\in\{\pm 1\}$ and define
\begin{align}\label{eq:generalized-blow-up}
    b_* = b_i + b_{i+1},\quad c_* = c_i + c_{i+1},\quad v_* = \epsilon_i v_i + \epsilon_{i+1} v_{i+1}.
\end{align}
We set $\beta^{\prime}_*=\beta_*=(b_*+\sqrt{-1}c_*,v_*)$ and leave all other $\beta_j$ unchanged. The resulting topological fan $\Delta^{\prime} = (\Sigma^{\prime}, \beta^{\prime})$ is called the generalized blow-up of $\Delta$ at $I$ with signs $(\epsilon_i,\epsilon_{i+1})$.
The winding numbers of the subdividing cones are 
 $w(\{i,*\})=\epsilon_{i+1}\,w(\{i,i{+}1\})$ and
 $w(\{*,i{+}1\})=\epsilon_i\,w(\{i,i{+}1\})$.
\end{definition}

The $b$-fan of $\Delta^{\prime}$ is the ordinary subdivision of $\Delta_b$ at $b_i+b_{i+1}$, so it is complete. Moreover,
\begin{align*}
    \det(v_i,v_*)&=\epsilon_{i+1}\det(v_i,v_{i+1})\in\{\pm1\},\\
    \det(v_*,v_{i+1})&=\epsilon_i\det(v_i,v_{i+1})\in\{\pm1\}.
\end{align*}
Thus $v_*$ is primitive and $\Delta^{\prime}$ is non-singular. If $\Delta$ is nice, then $c_*=0$, $b_*\in\Z^2$ and $b_*\equiv v_*\pmod2$, so $\Delta^{\prime}$ is also nice.

\begin{proposition}
    The identity map on the dense torus can be extended to an equivariant smooth morphism $\pi_{\epsilon_i, \epsilon_{i+1}}:X(\Delta^{\prime})\rightarrow X(\Delta)$. The extension is unique. Moreover, it maps the characteristic submanifold corresponding to the new ray $*$ to the torus fixed point corresponding to the original cone $I$.
\end{proposition}
\begin{proof}
Put $J_-=\{i,*\}$ and $J_+=\{*,i+1\}$, and denote by $S'_J$ the
semigroup associated to a maximal cone $J\in\Sigma'$.
Since all other maximal cones and their generators are unchanged,
by Theorem \ref{thm-smoothness-criterion} it suffices to verify
\begin{align*}
    S_I\subseteq S'_{J_-},
\qquad
S_I\subseteq S'_{J_+}.
\end{align*}

For $j\in I$, put $\mu_j=(1,\epsilon_j)$. Then
\begin{align*}
    \beta_*=\beta_i\mu_i+\beta_{i+1}\mu_{i+1}.
\end{align*}

Let $\gamma_i,\gamma_*$ be the basis dual to $\beta_i,\beta_*$.
Pairing with these two generators gives
\begin{align*}
    \alpha_i^I=\gamma_i+\mu_i\gamma_*,
\qquad
\alpha_{i+1}^I=\mu_{i+1}\gamma_*.
\end{align*}
Left multiplication by $\mu_j$ sends a character $\gamma$ to $\gamma$
if $\epsilon_j=1$, and to $\overline{\gamma}$ if $\epsilon_j=-1$.
Thus both characters belong to $S'_{J_-}$.
Since this semigroup is stable under conjugation, we obtain
$S_I\subseteq S'_{J_-}$.
The same argument for $J_+$ proves the other inclusion.
Theorem \ref{thm-smoothness-criterion} therefore gives the unique equivariant smooth extension.
\end{proof}

\begin{remark}
    More generally, we may keep the same $v_*$ and use the choice
    \begin{align*}
        b_* = \lambda b_i + \mu b_{i+1},\quad
        c_* = \lambda c_i + \mu c_{i+1},\quad \lambda,\mu>0.
    \end{align*}
    Then $\beta_*=\beta_i(\lambda,\epsilon_i)+\beta_{i+1}(\mu,\epsilon_{i+1})$. On the dense torus in the chart corresponding to $\{i,*\}$, the identity map is represented by
    \begin{align*}
        (x,y) \mapsto (xy^{\frac{\lambda+\epsilon_i}{2}}\bar{y}^{\frac{\lambda-\epsilon_i}{2}}, y^{\frac{\mu+\epsilon_{i+1}}{2}}\bar{y}^{\frac{\mu-\epsilon_{i+1}}{2}})
    \end{align*}
    and on the dense torus in the chart corresponding to $\{*,i+1\}$ by
    \begin{align*}
        (x,y) \mapsto (x^{\frac{\lambda+\epsilon_i}{2}}\bar{x}^{\frac{\lambda-\epsilon_i}{2}}, x^{\frac{\mu+\epsilon_{i+1}}{2}}\bar{x}^{\frac{\mu-\epsilon_{i+1}}{2}}y).
    \end{align*}
    By Proposition~\ref{prop-local-criterion}, the map extends smoothly if and only if both $\lambda$ and $\mu$ are positive odd integers.
\end{remark}

\begin{remark}
    If one replaces the signs $(\epsilon_i,\epsilon_{i+1})$ by $(-\epsilon_i,-\epsilon_{i+1})$, then $v_*$ is replaced by $-v_*$ while $b_*$ and $c_*$ remain unchanged. Equivalently, $\beta_*$ is replaced by $\beta_*\mu_0$ where $\mu_0 = \begin{pmatrix}
        1 & 0 \\ 0 & -1
    \end{pmatrix}$. By \cite[Lemma 2.7(1), Cor.~8.2]{Ishida:2013Top}, the resulting topological toric manifolds are equivariantly diffeomorphic after forgetting the omniorientations. The two omniorientations differ by reversing the orientation of the new characteristic submanifold.
\end{remark}

Now we define the operation of generalized blow-downs. Note that it is not quite the inverse operation to generalized blow-ups.

\begin{definition}[Generalized blow-down]
    Let $\Delta^{\prime}$ and $\Delta$ be two-dimensional topological fans, where $\Delta^{\prime}$ is {\it almost} a generalized blow-up of $\Delta$, in the sense that we relax the restrictions on $b_*$ and $c_*$ in \eqref{eq:generalized-blow-up}. Then we say that $\Delta$ is a generalized blow-down of $\Delta^{\prime}$.
\end{definition}

\section{Classification results of topological toric surfaces}\label{sec-classification}

In this section we prove some classification results of topological toric surfaces. When considering only $\Delta_v$, generalized blow-ups and blow-downs mean the corresponding operations on its cyclic sequence of vectors. 
\begin{notation}
    We use the notation $\leftrightarrows$ to denote either a generalized blow-up or a generalized blow-down.
\end{notation}

\begin{remark}
Denote the new ray created by the generalized blow-up centered at the cone $(v_i,v_{i+1})$ by $v^{\prime}$. By Definition~\ref{D:Bo}, we have $v^{\prime} = \pm v_i \pm v_{i+1}$, and this vector is already primitive. All four choices are called generalized blow-ups. By Proposition~\ref{prop-blowup-intersections}, the new characteristic submanifold has self-intersection
\[
    D_*^2=-\epsilon_i\epsilon_{i+1}\det(v_i,v_{i+1}),\qquad
    v^{\prime}=\epsilon_i v_i+\epsilon_{i+1}v_{i+1}.
\]
When a distinction is needed, we specify that the generalized blow-up has exceptional self-intersection $-1$ or $+1$.
\end{remark}

\smallskip

Let $\Delta_v$ be the $v$-part of a complete non-singular 2-dimensional topological fan $\Delta$. Label its rays counterclockwise in the $b$-fan. We use the Poincar\'e dual classes $D_i$ and the intersection conventions of Subsection~\ref{subsec-intersection-data}, with $i=1, \dots, m$. Note that $D_i D_{i+1}=\pm1$ because of the smoothness of $X$. These numerical data can be encoded by decorated cycles
\begin{align*}
    (D_1^2,D_1 D_2,D_2^2,D_2 D_3, \dots, D_m^2, D_m D_1),
\end{align*}
where $D_i^2$ is placed at the \(i\)-th vertex and $D_i D_{i+1}$ is placed
on the edge between the \(i\)-th and \((i+1)\)-st vertices. 

\smallskip

\begin{proposition}\label{prop-v-fan-reconstruction}
    The decorated cycle determines $\Delta_v$ up to a lattice automorphism in $\mathrm{GL}_2(\Z)$.
\end{proposition}
\begin{proof}
    Put $a_i=D_iD_{i+1}$ and $d_i=D_i^2$. By \eqref{eq-adjacent-intersection}, the vectors $v_1,v_2$ form a basis of $\Z^2$ with determinant $a_1$. After an $\mathrm{SL}_2(\Z)$-transformation, we may assume that $v_1=e_1$ and $v_2=a_1e_2$. By \eqref{eq-surface-intersection-relation}, we have
    \[
        v_{i+1}=-a_i a_{i-1}v_{i-1}-a_i d_i v_i,
    \]
    since $a_i^2=1$. Applying this formula successively for $i=2, \dots, m-1$ determines all remaining vectors. The cyclic order specifies the cones, so the claim follows.
\end{proof}

\smallskip

Now we study the effect of generalized blow-ups and blow-downs on the decorated cycles.

\begin{proposition}\label{prop-blowup-intersections}
    Let $\{v_i,v_{i+1}\}$ be a cone in the $v$-fan. Then $D_i D_{i+1} = \det(v_i,v_{i+1}) = \pm 1$. After inserting $v_* = \epsilon_{i}v_{i} +\epsilon_{i+1}v_{i+1}$, the two new mutual intersection numbers $D_i D_*$ and $D_* D_{i+1}$ are $\epsilon_{i+1}D_i D_{i+1}$ and $\epsilon_{i}D_i D_{i+1}$ respectively, and the self-intersection $D_*^2$ is $-\epsilon_{i}\epsilon_{i+1}D_i D_{i+1}\in\{\pm 1\}$. Moreover, the self-intersection numbers of the two adjacent characteristic submanifolds become $D_i^2 + D_*^2$ and $D_*^2 + D_{i+1}^2$ respectively. Equivalently, the local transformation on the self-intersection cycle is $(a,b)\mapsto (a+d,d,b+d)$ where $d\in\{\pm 1\}$.
\end{proposition}
\begin{proof}
    Put $s=\det(v_i,v_{i+1})=D_iD_{i+1}\in\{\pm1\}$, and denote by $\widetilde D_j$ the class corresponding to $v_j$ after the insertion. By \eqref{eq-adjacent-intersection}, we have
    \begin{align*}
        \widetilde D_iD_*&=\det(v_i,v_*)=\epsilon_{i+1}s,\\
        D_*\widetilde D_{i+1}&=\det(v_*,v_{i+1})=\epsilon_i s.
    \end{align*}
    Applying \eqref{eq-surface-intersection-relation} to the new ray and we have
    \begin{align*}
        d:=D_*^2=-\frac{\det(v_i,v_{i+1})}
        {\det(v_i,v_*)\det(v_*,v_{i+1})}
        =-\frac{s}{(\epsilon_{i+1}s)(\epsilon_i s)}
        =-\epsilon_i\epsilon_{i+1}s.
    \end{align*}
    In particular, $d = \pm1$.

    Now we compute the self-intersection at $v_i$. The adjacent vectors after the insertion are $v_{i-1}$ and $v_*$. Again by \eqref{eq-surface-intersection-relation},
    \begin{align*}
        \widetilde D_i^2
        &=-\frac{\det(v_{i-1},v_*)}
        {\det(v_{i-1},v_i)\det(v_i,v_*)}\\
        &=-\frac{\epsilon_i\det(v_{i-1},v_i)+\epsilon_{i+1}\det(v_{i-1},v_{i+1})}
        {\epsilon_{i+1}s\det(v_{i-1},v_i)}\\
        &=D_i^2-\epsilon_i\epsilon_{i+1}s=D_i^2+d.
    \end{align*}
    The same computation at $v_{i+1}$ gives $\widetilde D_{i+1}^2=D_{i+1}^2+d$. All other self-intersection numbers remain unchanged, since their neighboring vectors are unchanged. Hence the local transformation is $(a,b)\mapsto(a+d,d,b+d)$ as claimed.
\end{proof}
\begin{corollary}\label{cor-blow-downable}
    Suppose that $\Delta_v$ has $m\geq4$ rays. Then a ray $v_i$ admits a generalized blow-down if and only if $D_i^2\in\{\pm1\}$.
\end{corollary}

\smallskip

The operations of generalized blow-ups and blow-downs can be described in purely combinatorial terms as follows.

In the following local calculations, we write only the self-intersection numbers and suppress the mutual intersection numbers. Thus, in $(\dots, a, 0, b, \dots)$, we have $a=D_{i-1}^2$, $D_i^2=0$ and $b=D_{i+1}^2$. The dots stand for the part of the decorated cycle outside the displayed portion, whose vertex labels and edge signs remain unchanged.

We write $C\mapsto C'$ (respectively $C\dashmapsto C'$) if the decorated cycles $C$ and $C'$ are related by a generalized blow-up or blow-down (respectively a finite sequence of generalized blow-ups and blow-downs) on the $v$-fan side. With the edge signs suppressed, the elementary moves are
\[
    (a,b)\mapsto(a+d,d,b+d) \text{ or } (a+d,d,b+d) \mapsto (a,b),\qquad d\in\{\pm1\}.
\]
The suppressed edge signs are those induced by the chosen operations, as in Proposition~\ref{prop-blowup-intersections}. In particular, if an edge sign $s$ is replaced by $s_1,s_2$ in a blow-up with new self-intersection $d$, then $s_1s_2=-ds$. The inverse blow-down therefore replaces $s_1,s_2$ by $-ds_1s_2$. 

\begin{lemma}\label{lem-max-norm}
    Let $v_j$ be the vector with maximal Euclidean norm among all $v$-vectors $v_1, \dots, v_m$, then $D_j^2\in\{\pm 1, 0\}$.
\end{lemma}
\begin{proof}
    This is \cite{HigashitaniMasuda:2017}*{Lemma~1.3} in our notation. By \eqref{eq-surface-intersection-relation}, we have
    \[
        D_{j-1}D_j v_{j-1}+D_j^2 v_j+D_jD_{j+1}v_{j+1}=0.
    \]
    Taking the Euclidean inner product with $v_j$ and using $D_{j-1}D_j,D_jD_{j+1}\in\{\pm1\}$, we obtain
    \begin{align*}
        |D_j^2|\norm{v_j}^2
        &\leq |v_{j-1}\cdot v_j|+|v_{j+1}\cdot v_j|\\
        &< (\norm{v_{j-1}}+\norm{v_{j+1}})\norm{v_j}\\
        &\leq 2\norm{v_j}^2.
    \end{align*}
    where the last inequality uses the maximality of $\norm{v_j}$. Thus $|D_j^2|<2$, and the claim follows since $D_j^2\in\Z$.
\end{proof}

\begin{lemma}\label{lem-zero-slide}
    For any consecutive portion $(\dots, a, 0, b, \dots)$ of a decorated cycle, with the edge signs suppressed, one has
    \begin{align*}
        (\dots, a, 0, b,\dots) \dashmapsto (\dots, a+k, 0, b-k,\dots),
    \end{align*}
    for every $k\in\Z$. When the five displayed vertices are distinct, we also have
    \begin{align*}
        (\dots, p, a, 0, b, q,\dots) \dashmapsto (\dots, p, a+b, q,\dots).
    \end{align*}
\end{lemma}
\begin{proof}
    The first statement follows from the sequence
    \begin{align*}
        (a,0,b) \mapsto (a+1,1,1,b) \mapsto (a+1,0,b-1)
    \end{align*}
    where the second operation is contracting the second $+1$-vertex. Repeating this sequence or its inverse proves the claim for every $k\in\Z$. Now apply the $k=1-a$ case to the sequence $(p,a,0,b,q)$, we get
    \begin{align*}
        (p,a,0,b,q) \dashmapsto (p,1,0,a+b-1,q) \mapsto  (p-1,-1,a+b-1,q) \mapsto (p,a+b,q)
    \end{align*}
    where the last two operations are contracting the $+1$ and $-1$ vertices respectively.
\end{proof}

\begin{theorem}\label{thm-v-fan-classification}
    Every cyclic sequence $(v_1,\dots, v_m)$ arising as the $v$-fan of a topological toric surface can be transformed into the standard $\C\PP^2$-fan $(e_1,e_2,-e_1-e_2)$, up to an $\mathrm{SL}_2(\Z)$-transformation, by a finite sequence of generalized blow-ups and blow-downs. Equivalently, every decorated cycle arising from a topological toric surface can be reduced to $(1,1,1,1,1,1)$.
\end{theorem}
\begin{proof}
    First of all we reduce the number of rays to three. Suppose $m\geq 4$. Choose a ray $v_j$ with maximal Euclidean norm, then by Lemma \ref{lem-max-norm} we have $D_j^2\in\{\pm 1, 0\}$. If $D_j^2=\pm 1$, we can delete $v_j$ and thus reduce the number of rays by 1. Suppose $D_j^2=0$, we split into two cases $m\geq 5$ and $m=4$.

    If $m\geq 5$, then Lemma \ref{lem-zero-slide} allows us to replace $(D_{j-2}^2,D_{j-1}^2,0,D_{j+1}^2,D_{j+2}^2)$ by $(D_{j-2}^2,D_{j-1}^2 + D_{j+1}^2,D_{j+2}^2)$ thereby reducing the number of rays by 2.

    If $m=4$, again apply Lemma \ref{lem-zero-slide} to change the cycle to $(a,1,0,b)$ and contract the $+1$-vertex, then we obtain a 3-ray fan.

    Therefore it suffices to treat the 3-ray case. Put $a_i=\det(v_i,v_{i+1})$. By \eqref{eq-surface-intersection-relation}, the three self-intersection numbers are all $a_1a_2a_3\in\{\pm1\}$. If they are all $-1$, choose an adjacent pair $u,v$ with $\det(u,v)=-1$, insert $-u-v$ between them, and then contract the original third ray. On self-intersection cycles this gives
    \[
        (-1,-1,-1)\mapsto(0,1,0,-1)\mapsto(1,1,1).
    \]
    The resulting fan is $(u,-u-v,v)$, whose three edge determinants are $+1$, so it is the standard $\CC\PP^2$-fan up to an $\mathrm{SL}_2(\Z)$-transformation.

    Now suppose that $D_1^2=D_2^2=D_3^2=1$. After a cyclic relabeling and an $\mathrm{SL}_2(\Z)$-transformation, the fan is either $(e_1,e_2,-e_1-e_2)$ (i.e., the standard $\CC\PP^2$ fan) or $(e_1,e_2,e_1+e_2)$. It is straightforward to check that the latter can be reduced to the former by the sequence of operations
\begin{align*}
    (e_1,e_2,e_1+e_2)&\mapsto (e_1,e_2,-e_1-2e_2,e_1+e_2) \\
    &\mapsto (e_1,e_2,-e_1-e_2,-e_1-2e_2,e_1+e_2) \\
    &\mapsto (e_1,e_2,-e_1-e_2,-e_1-2e_2,-e_2,e_1+e_2) \\
    &\mapsto (e_1,e_2,-e_1-e_2,-e_2,e_1+e_2) \\
    &\mapsto (e_1,e_2,-e_1-e_2,-e_2) \\
    &\mapsto (e_1,e_2,-e_1-e_2).
\end{align*}
\end{proof}

\smallskip

\subsection{Sequences of generalized blow-ups and blow-downs}

For fans with $c_j=0$ for every ray, we use the notation $(\Delta_b,\Delta_v)$.

Denote the standard topological fan of $\CC\PP^2$ by $\Delta^{\CC\PP^2}$, with $b$-fan $\Delta_b^{\CC\PP^2}$ and $v$-fan $\Delta_v^{\CC\PP^2}$.

\begin{lemma}\label{lem-string-of-vectors}
    Let $(v_0, \dots, v_l)$ be a sequence of primitive vectors in $\Z^2$ such that $|\det(v_i,v_{i+1})|=1$ for all $i$, and suppose that $|\det(v_0,v_{l})|=1$. Then this sequence can be transformed into $(v_0,v_l)$ by a finite sequence of generalized insertions and deletions that never delete the two endpoints $v_0$ and $v_l$.
\end{lemma}
\begin{proof}
    We argue by induction on the number of interior vectors. The assertion is clear when $l=1$. Since $|\det(v_0,v_l)|=1$, a change of lattice basis allows us to assume that $v_0=e_1$ and $v_l=e_2$. Choose an interior vector $v_i$ with maximal Euclidean norm among the interior vectors. Every nonzero integral vector has norm at least $1$, so $v_i$ also has maximal norm in the whole sequence.

    Since $(v_{i-1},v_i)$ is a $\Z$-basis, we can write
    \[
        v_{i+1}=a v_{i-1}+b v_i,\qquad a\in\{\pm1\},\quad b\in\Z.
    \]
    As in Lemma~\ref{lem-max-norm}, we have
    \begin{align*}
        |b|\norm{v_i}^2
        &\leq |v_{i+1}\cdot v_i|+|v_{i-1}\cdot v_i|\\
        &< (\norm{v_{i+1}}+\norm{v_{i-1}})\norm{v_i}
        \leq 2\norm{v_i}^2.
    \end{align*}
    The strict inequality follows because both neighboring vectors are linearly independent of $v_i$. Thus $b\in\{0,\pm1\}$. If $b=\pm1$, then $v_i=bv_{i+1}-abv_{i-1}$, so we can delete $v_i$ and apply the induction hypothesis.

    Suppose $b=0$. Put $u=v_{i-1}$ and $w=v_i$, so $v_{i+1}=au$ with $a\in\{\pm1\}$. Since the two endpoints are linearly independent, $u$ and $au$ cannot both be endpoints. Reversing the sequence and relabeling if necessary, we may assume that $au$ is an interior vector. Then $t=v_{i+2}$ exists, and the local pattern is $(u,w,au,t)$.

    For $s\in\{\pm1\}$, the operations
    \[
        (u,w,au)\mapsto(u,w+su,w,au)\mapsto(u,w+su,au)
    \]
    are allowed, since $w=(w+su)-sa(au)$. Repeating them, we can replace $w$ by $w+ku$ for any $k\in\Z$, leaving all other vectors unchanged.

    Since $|\det(u,t)|=1$, choose $\eta\in\{\pm1\}$ such that
    \[
        \det(u,\eta t)=\det(u,w).
    \]
    As $(u,w)$ is a $\Z$-basis, we have $au+\eta t=w+ku$ for some $k\in\Z$. Therefore
    \begin{align*}
        (u,w,au,t)\dashmapsto (u,au+\eta t,au,t)\\
        &\mapsto(u,au+\eta t,t)\mapsto(u,t).
    \end{align*}
    Both deletions are allowed: $au=(au+\eta t)-\eta t$, and $au+\eta t$ is a signed sum of $u$ and $t$. Both removed vectors are interior vectors, so the endpoints are unchanged and the number of interior vectors decreases by two. The induction completes the proof.
\end{proof}

\begin{theorem}
    Let $\Delta_v$ be the $v$-part of a complete non-singular 2-dimensional topological fan, with cyclically ordered rays $(v_1,\dots, v_n)$, $n\geq3$. Then there exists a complete $b$-fan $\Delta_b$ such that $(\Delta_b,\Delta_v)$ is nice and admits a sequence of generalized blow-ups and blow-downs
    \begin{align*}
        (\Delta_b^0,\Delta_v^0)=(\Delta_b,\Delta_v)
        \leftrightarrows(\Delta_b^1,\Delta_v^1)\leftrightarrows\cdots
        \leftrightarrows(\Delta_b^{\CC\PP^2},\Delta_v^{\CC\PP^2}).
    \end{align*}
    Every fan in the sequence is nice. The terminal fan is understood up to the simultaneous action of $\mathrm{GL}_2(\Z)$ on the $b$- and $v$-vectors.
\end{theorem}

\begin{proof}
    Since $|\det(v_1,v_2)|=1$, we may choose lattice coordinates with $v_1=e_1$ and $v_2=e_2$. Write $v_3=ae_1+be_2$, where $a\in\{\pm1\}$ and $b\in\Z$.

    Put $r_0=v_3$. We first insert vectors $r_1,\dots, r_N$ between $e_2$ and $r_0$, with each $r_j$ inserted between $e_2$ and $r_{j-1}$, such that
    \[
        r_N=-e_1-e_2,\qquad r_j=\pm r_{j-1}\pm e_2.
    \]
    Indeed, $-e_1-e_2=-ar_0+(ab-1)e_2$. If $a=b=-1$, take $N=0$. If $a=b=1$, take $N=2$, $r_1=-r_0-e_2$ and $r_2=r_1+e_2$. In all other cases, put $k=ab-1\neq0$, $N=|k|$, and set
    \[
        r_1=-ar_0+\mathrm{sgn}(k)e_2,\qquad
        r_j=r_{j-1}+\mathrm{sgn}(k)e_2\quad(2\leq j\leq N).
    \]
    These choices give the required endpoint. In every case,
    \[
        N+1\equiv b\pmod2,\qquad
        r_j\equiv e_1+(b+j)e_2\pmod2\quad(0\leq j\leq N).
    \]

    Now we choose the initial $b$-fan. Put $b_1=e_1$, $b_2=e_2$ and
    \[
        t_j=-e_1-(N-j+1)e_2\quad(0\leq j\leq N),\qquad b_3=t_0.
    \]
    Choose integral vectors $b_4,\dots, b_n$ in this counterclockwise order, with distinct directions in the open sector from $b_3$ to $b_1$, satisfying $b_i\equiv v_i\pmod2$. This is possible by choosing disjoint open subsectors in that order and taking an integral vector in the prescribed congruence class in each subsector. Then $(b_1, \dots, b_n)$ is a complete fan. Moreover,
    \[
        t_j\equiv e_1+(N-j+1)e_2
        \equiv e_1+(b+j)e_2\equiv r_j\pmod2.
    \]
    In particular $b_3\equiv v_3\pmod2$. Taking all $c$-vectors to be zero, we obtain a nice topological fan $(\Delta_b,\Delta_v)$.

    For the first $N$ insertions on the $v$-side, insert the corresponding $b$-vectors $t_j=t_{j-1}+b_2$. Each step subdivides one cone of the $b$-fan and preserves the nice condition. This gives
    \begin{align*}
        \widetilde\Delta_v&=(v_1,v_2,r_N,r_{N-1},\dots, r_0, v_4,\dots, v_n),\\
        \widetilde\Delta_b&=(b_1,b_2,t_N,t_{N-1},\dots, t_0, b_4,\dots, b_n).
    \end{align*}
    When $N=0$, the blocks $(r_N,\dots, r_0)$ and $(t_N,\dots, t_0)$ each consist of a single vector.

    Apply Lemma~\ref{lem-string-of-vectors} to the consecutive portion
    \[
        (r_N,r_{N-1},\dots, r_0, v_4,\dots, v_n, v_1).
    \]
    Its endpoints satisfy $|\det(r_N,v_1)|=1$. Hence it can be reduced to $(r_N,v_1)$ by insertions and deletions that keep both endpoints fixed. In particular, when $N=0$, the vector $r_0=v_3$ is retained.

    We perform these operations simultaneously on the $b$-side. Whenever a vector $v_*=\pm v'\pm v''$ is inserted between adjacent vectors $v',v''$, insert $b_*=b'+b''$ between the corresponding $b$-vectors. Whenever a $v$-vector is deleted, delete its corresponding $b$-vector. All internal $b$-rays of this portion lie in the interior of the fixed strongly convex cone $C=\angle(t_N,b_1)$. An insertion stays between its adjacent rays and inside $C$. After a deletion, the two remaining adjacent rays still span a strongly convex cone inside $C$. Thus the rays in $C$ continue to subdivide $C$, while the other two cones remain unchanged, so every $b$-fan is complete.

    At each insertion, $b_*$ is integral and
    \[
        b_*=b'+b''\equiv v'+v''\equiv v_*\pmod2.
    \]
    Deletions preserve these conditions on the remaining rays. All $c$-vectors remain zero, and every $v$-fan remains non-singular by the allowed operations. Thus every intermediate topological fan is nice. At the end, both parts are $(e_1,e_2,-e_1-e_2)$. Returning to the original lattice coordinates gives the asserted terminal fan, since simultaneous lattice changes preserve niceness.
\end{proof}

\subsection{Regular deformations + generalized blow-ups and blow-downs}

First we define regular deformations of topological fans, see \cite[Definition 3.1]{Yu:2011On-}.

\begin{definition}\label{def-regular-deformation}
    Let $\Delta^t=(\Sigma,\beta^t)$, $t\in[0,1]$, be a family of complete non-singular topological fans of dimension $n$ with a fixed underlying simplicial complex $\Sigma$. We call this family a \emph{regular deformation} if, writing
    \[
        \beta_i^t=(b_i^t+\sqrt{-1}c_i^t,v_i),\qquad i\in\Sigma^{(1)},
    \]
    the vectors $b_i^t,c_i^t\in\R^n$ depend smoothly on $t$ and $v_i\in\Z^n$ is independent of $t$. We write $\Delta^0\sim_{\mathrm{reg}}\Delta^1$ if they are joined by a regular deformation.
\end{definition}

In the sequence below, the nice condition is imposed on the displayed fans. The intermediate fans along a regular deformation need only be complete and non-singular. Indeed, requiring $b_i^t\in\Z^n$ for every $t$ would force each $b_i^t$ to be constant.

\begin{theorem}\label{thm-2}
    Let $(\Delta_b^0,\Delta_v^0)$ be a 2-dim nice topological fan. Then there exists a zig-zag sequence of nice topological fans
    \begin{align*}
        (\Delta_b^0,\Delta_v^0) &\sim_{\mathrm{reg}} (\widehat{\Delta_b^0},\Delta_v^0)\leftrightarrows (\Delta_b^1,\Delta_v^1)\\
        &\sim_{\mathrm{reg}} (\widehat{\Delta_b^1},\Delta_v^1) \leftrightarrows\cdots\sim_{\mathrm{reg}} (\Delta_b^{\CC\PP^2},\Delta_v^{\CC\PP^2}).
    \end{align*}
    The terminal fan is understood up to the simultaneous action of $\mathrm{SL}_2(\Z)$ on the $b$- and $v$-vectors.
\end{theorem}

\begin{lemma}\label{lem-2}
    Let $\Delta^i=(\Sigma, \beta^i)$, $i=0,1$ be two complete non-singular two-dimensional topological fans with the same $v$-part. Suppose their labeled $b$-rays have the same cyclic orientation. Then $\Delta^0$ and $\Delta^1$ are regularly deformation equivalent.
\end{lemma}
\begin{proof}
    After reversing the cyclic labeling if necessary, we may assume that both $b$-fans are labeled counterclockwise. Denote their $b$-fans by $\Delta_b^0$ and $\Delta_b^1$, and denote their rays by $b_i^j = r_i^j (\cos\theta_i^j, \sin\theta_i^j)$ where $i=1, \dots, m$, $j = 0, 1$, with $\theta_1^j < \theta_2^j < \cdots < \theta_m^j<\theta_1^j+2\pi$. Denote $\theta_{m+1}^j = \theta_1^j + 2\pi$ and $\delta_i^j = \theta_{i+1}^j - \theta_i^j$, then the complete-fan condition is equivalent to $0<\delta_i^j<\pi$ and $\sum_{i=1}^m \delta_i^j = 2\pi$. Clearly the set $P=\{(\delta_1, \dots,\delta_m):0<\delta_i<\pi,\sum\delta_i = 2\pi\}$ is convex. Therefore the path
    \begin{align*}
        \delta_i(t) = (1-t)\delta_i^0 + t\delta_i^1
    \end{align*}
    is contained in $P$. Similarly, define the path for the radial coordinates by
    \begin{align*}
        r_i(t) = \exp((1-t)\log r_i^0 + t\log r_i^1).
    \end{align*}
    Set
    \begin{align*}
        \theta_1(t)&=(1-t)\theta_1^0+t\theta_1^1,\\
        \theta_i(t)&=\theta_1(t)+\sum_{k=1}^{i-1}\delta_k(t),\qquad i=2, \dots, m,
    \end{align*}
    and define
    \begin{align*}
        b_i(t)&=r_i(t)(\cos\theta_i(t),\sin\theta_i(t)),\\
        c_i(t)&=(1-t)c_i^0+tc_i^1.
    \end{align*}
    Then $\beta_i^t=(b_i(t)+\sqrt{-1}c_i(t),v_i)$ defines a regular deformation from $\Delta^0$ to $\Delta^1$, since the $b$-fan stays complete and the $v$-part is fixed.
\end{proof}

\begin{lemma}\label{lem-1}
    Let $(\Delta_b,\Delta_v)$ be a 2-dim nice topological fan with $m\geq 4$ rays, and suppose a $v$-ray $v_i$ is generalized blow-downable, i.e., $v_i = \pm v_{i-1} \pm v_{i+1}$. Then $(\Delta_b,\Delta_v)$ is regularly deformation equivalent to a nice topological fan $(\widehat{\Delta_b},\Delta_v)$ with $\widehat{b_i}=\widehat{b_{i-1}}+\widehat{b_{i+1}}$. In particular, the generalized blow-down on the $v$-fan side lifts to a generalized blow-down on the whole topological fan.
\end{lemma}

\begin{proof}    
    We first choose a complete fan with $m$ rays having the same cyclic orientation as $\Delta_b$, such that its $i$-th ray lies in the interior of the strongly convex cone spanned by its two neighbors. Since $m\geq4$, we can obtain such a fan by inserting a ray into a cone of a complete fan with $m-1$ rays. In sufficiently small open sectors around these rays, choose integral vectors $\widetilde{b_j}\equiv v_j\pmod2$. Every congruence class modulo $2$ has integral vectors in any open sector, so the choices can be made while preserving completeness, the cyclic orientation, and the interior-cone condition at $i$.

    Since $\widetilde{b_i}$ lies in the interior of a rational cone, there exist positive integers $A,B,C$ such that
    \[
        A\widetilde{b_{i-1}}+C\widetilde{b_{i+1}}
        =B\widetilde{b_i},\qquad \gcd(A,B,C)=1.
    \]
    Since $v_i=\pm v_{i-1}\pm v_{i+1}$, non-singularity gives $|\det(v_{i-1},v_{i+1})|=1$. Hence $\widetilde{b_{i-1}}$ and $\widetilde{b_{i+1}}$ are linearly independent modulo $2$. Reducing the displayed relation modulo $2$ gives
    \[
        (A-B)\widetilde{b_{i-1}}+(C-B)\widetilde{b_{i+1}}=0
        \quad\text{in }\mathbb F_2^2.
    \]
    Thus $A,B,C$ have the same parity. Since their greatest common divisor is $1$, they are all odd.

    Set $\widehat{b_{i-1}}=A\widetilde{b_{i-1}}$, $\widehat{b_i}=B\widetilde{b_i}$, $\widehat{b_{i+1}}=C\widetilde{b_{i+1}}$, and $\widehat{b_j}=\widetilde{b_j}$ for the remaining indices. These positive rescalings preserve the rays and their cyclic orientation, while oddness gives $\widehat{b_j}\equiv v_j\pmod2$ for every $j$. Taking all $c$-vectors to be zero, we obtain a nice fan satisfying $\widehat{b_i}=\widehat{b_{i-1}}+\widehat{b_{i+1}}$. Lemma~\ref{lem-2} gives the required regular deformation. Deleting the $i$-th ray now reverses a generalized blow-up, as claimed.
\end{proof}

\begin{proof}[Proof of Theorem \ref{thm-2}]
    Label the $b$-rays counterclockwise. By Theorem~\ref{thm-v-fan-classification}, we can choose a sequence of generalized blow-ups and blow-downs
    \[
        \Delta_v^0\leftrightarrows\Delta_v^1\leftrightarrows\cdots\leftrightarrows\Delta_v^n,
        \qquad \Delta_v^n=(u,w,-u-w),\quad \det(u,w)=1.
    \]
    The sequence constructed there keeps at least three rays at every stage. In particular, every blow-down starts with at least four rays.

    It suffices to lift each step to the whole topological fan, allowing regular deformations between successive operations. If a step inserts $v_*=\pm v'\pm v''$, put $b_*=b'+b''$ and $c_*=0$. This subdivides a cone of the $b$-fan, and $b_*\equiv v'+v''\equiv v_*\pmod2$, so the new fan remains nice. If a step deletes $v_*$, apply Lemma~\ref{lem-1} to deform the current fan to a nice fan satisfying $b_*=b'+b''$, where $b',b''$ are its neighboring vectors. The generalized blow-down then gives the next nice topological fan. Each step preserves the counterclockwise order of the labeled $b$-rays.

    At the end, the $v$-part is already $(u,w,-u-w)$. The complete $b$-fan with the same three vectors has the same cyclic orientation as the current $b$-fan, since $\det(u,w)=1$. Apply Lemma~\ref{lem-2} once more, keeping the $v$-part fixed, to deform the $b$-part to $(u,w,-u-w)$. The resulting topological fan is the simultaneous image of the standard $\CC\PP^2$-fan under the matrix with columns $u,w$, which belongs to $\mathrm{SL}_2(\Z)$.
\end{proof}

\section{Almost complex structures on topological toric surfaces}

Throughout this section, $X$ denotes a topological toric surface. Let $X_1, \dots, X_m$ be its characteristic submanifolds, cyclically ordered according to the $b$-fan, and let $D_i = \mathrm{PD}[X_i]\in H^2(X,\Z)$ be the Poincar\'e dual classes. All indices are understood modulo $m$.

The following general theorem is due to Wu; see 
Ref.~\cite{Gompf:19994-M}*{p.~30} for more details.

\begin{theorem}
    Let $X$ be a closed oriented smooth 4-manifold. Then $X$ admits an almost complex structure that is compatible with the prescribed orientation if and only if there exists a class $c\in H^2(X;\Z)$ such that $c\equiv w_2(X)\mod 2$ and $c^2=3\sigma(X)+2\chi(X)$, where $\sigma(X)$ and $\chi(X)$ are the signature and Euler characteristic of $X$ respectively. Here, $w_2(X)$ is the second Stiefel-Whitney class of $X$.
\end{theorem}

We record some identities of characteristic classes needed in the proof of Theorem \ref{T:even=acs}.

\begin{proposition}\label{prop-char-classes-identities}
    (1) Let $X$ be a TTM. Then the second Stiefel-Whitney class $w_2(X)$ is the mod 2 reduction of the class $\sum_{i=1}^m D_i$, where $D_i=\mathrm{PD}[X_i]$ is the Poincar\'e dual class of the characteristic submanifold $X_i$.

    (2) For a 2-dim TTM $X$, the signature $\sigma(X)$ is 
    \begin{align*}
        \sigma(X) = \frac{1}{3}\langle p_1(X), [X] \rangle
    \end{align*}
    where $p_1(X)$ is the first Pontryagin class of $X$. Note that, by the IFM paper, the total Pontryagin class of a TTM is $\prod_{i}(1+D_i^2)$ and therefore $p_1(X) = \sum_i D_i^2$.

    (3) $\chi(X)$ is the number of maximal cones in the $v$-fan.
\end{proposition}
\begin{proof}
    (1) The total Stiefel-Whitney class of $X$ is given by $\prod_{i}(1+D_i)$, viewed as an element in $H^*(X;\Z/2\Z)$.

    (2) is the special case of Hirzebruch signature theorem for 4-manifolds.

    (3) follows from the fact that $\chi(X) = \chi(X^{(\C^*)^2})$, and that $(\C^*)^2$-fixed points are in 1-1 correspondence with the maximal cones.
\end{proof}

We also need the following result of van der Blij, see \cite{Milnor:1973Sym}*{p.~24}.

\begin{lemma}\label{lem-lattice}
    Let $L$ be a unimodular integral lattice, and let $k\in L$ be a characteristic element. Then $k^2 \equiv \sigma(L)\mod 8$.
\end{lemma}

The main result of this section is the following.

\begin{theorem}\label{T:even=acs}
    Let $X$ be a 2-dimensional TTM, and let $N_-$ be the number of negatively oriented cones in its $v$-fan. Then $X$ admits an almost complex structure that is compatible with the canonical orientation on the open dense torus $(\C^*)^2$ if and only if $N_-$ is even.
\end{theorem}
\begin{proof}
    First we prove the sufficiency. Assume $N_-$ is even. We shall construct a class $c$ satisfying the two conditions in Wu's criterion. Consider
    \begin{align*}
        c = \sum_{i=1}^m s_i D_i
    \end{align*}
    where $s_i\in\{\pm 1\}$. Then clearly $c$ is congruent to $w_2(X)$ modulo 2. Now we compute
    \begin{align*}
        c^2 &= \sum_{i=1}^m  D_i^2 + 2\sum_{i=1}^m s_i s_{i+1} D_i D_{i+1} \\
        &= 3\sigma(X) + 2\sum_{i=1}^m s_i s_{i+1} D_i D_{i+1}
    \end{align*}
    
    Denote the mutual intersection number $D_i D_{i+1}$ by $a_i = \pm 1$. Then the equation becomes
    \begin{align*}
        c^2 = 3\sigma(X) + 2\sum_{i=1}^m s_i s_{i+1} a_i
    \end{align*}
    We want
    \begin{align*}
        c^2 = 3\sigma(X) + 2 \chi(X)
    \end{align*}
    therefore we need 
    \begin{align*}
        \sum_{i=1}^m s_i s_{i+1} a_i = \chi(X) = m
    \end{align*}
    each term on the LHS is either $+1$ or $-1$, therefore we need $s_i s_{i+1} a_i = 1$ for all $i$. The existence of such $s_i$'s is equivalent to the condition that the number of $-1$'s in $\{a_i\}$ is even, which is exactly the condition that $N_-$ is even.

    \smallskip

    Then we prove the necessity. Assume the existence of an almost complex structure. By Wu's criterion there exists $c\in H^2(X,\Z)$ such that $c\equiv w_2(X)\mod 2$ and $c^2 = 3\sigma(X)+2\chi(X)$. Let $c_{st}=\sum_{i=1}^m D_i$. Then by Proposition \ref{prop-char-classes-identities} we have $c_{st}\equiv w_2(X)\mod 2$. Therefore both $c$ and $c_{st}$ determine the characteristics elements of the unimodular intersection lattice. By Lemma \ref{lem-lattice}, we have $c^2\equiv c_{st}^2\mod 8$. But Proposition \ref{prop-char-classes-identities}  gives $c_{st}^2 = 3\sigma(X)+2\chi(X)-4N_-$. Therefore
    \begin{align*}
        3\sigma(X)+2\chi(X) \equiv 3\sigma(X)+2\chi(X)-4N_- \mod 8.
    \end{align*}
    Thus $N_- \equiv 0\mod 2$.
\end{proof}

\begin{corollary}
    For every omnioriented topological toric surface, we have
    \begin{align*}
        \sigma(X) + \chi(X) \equiv 2N_- \mod4.
    \end{align*}
    In particular, the parity of $N_-$ depends only on the oriented diffeomorphism type of $X$.
\end{corollary}

\medskip

We call an omniorientation \emph{positive} if all its fixed-point signs are $+1$. By \eqref{eq-adjacent-intersection}, this means $D_iD_{i+1}=1$ for every $i$.

\begin{corollary}\label{C:acs}
    Let $X$ be a topological toric surface with its canonical orientation, and fix an omniorientation extending it. Let $N_-$ be the number of negative fixed-point signs for this omniorientation. The following are equivalent:
    (1) $X$ admits an almost complex structure that is compatible with the canonical orientation on the dense torus.
    (2) $N_-$ is even.
    (3) $X$ admits a positive omniorientation extending the canonical orientation.
    (4) $X$ admits a $(S^1)^2$-invariant almost complex structure that is compatible with the canonical orientation on the dense torus.
\end{corollary}
\begin{proof}
    The equivalence of (1) and (2) is Theorem~\ref{T:even=acs}. Put $a_i=D_iD_{i+1}$. Changing the orientation of $X_i$ by a sign $s_i\in\{\pm1\}$ replaces $D_i$ by $s_iD_i$, so the fixed-point signs become $s_i s_{i+1}a_i$. Thus a positive omniorientation extending the orientation of $X$ exists if and only if we can choose $s_i$ such that
    \[
        s_i s_{i+1}a_i=1,\qquad i=1,\dots, m,\qquad s_{m+1}=s_1.
    \]
    Multiplying these equations gives $\prod_{i=1}^m a_i=(-1)^{N_-}=1$. Note that replacing $D_i$ by $s_i D_i$ is equivalent to replacing the corresponding ray $\beta_i = (b_i+\sqrt{-1}c_i,v_i)$ in the topological fan by $(b_i+\sqrt{-1}c_i,s_i v_i)$. Conversely, if this product is $1$, set $s_1=1$ and $s_{i+1}=s_i a_i$ for $i=1, \dots, m$. Then $s_{m+1}=s_1$, and all the equations hold. This proves the equivalence of (2) and (3).

    The restricted $(S^1)^2$-action on $X$ is locally standard and its orbit space is a polygon, so $X$ is a quasitoric manifold; see \cite{Ishida:2013Top}*{\S10}. By \cite{Kustarev:2009aa}*{Theorem 1}, a positive omniorientation induces a $(S^1)^2$-invariant almost complex structure compatible with that omniorientation. This proves (3)$\Rightarrow$(4). Conversely, an invariant almost complex structure preserves the tangent bundles of the characteristic submanifolds. Their induced complex orientations give positive signs at every fixed point, proving (4)$\Rightarrow$(3).
\end{proof}

\begin{remark}
    If an invariant almost complex structure is required to induce the fixed omniorientation, the condition is $N_-=0$. In the corollary, only the orientation of $X$ is fixed, and the orientations of the characteristic submanifolds may be changed. Hence the condition is that $N_-$ is even.
\end{remark}

\section{Chern number duality of transpolar pairs}

In this section we define the transpolar pairs in 2-dimensional cases. Let $\Delta=(\Sigma,\beta)$ be an $2$-dim topological fan. Denote the generators of the cohomology of the corresponding TTM corresponding to the rays $(b_i,v_i)_{i=1}^m$ by $D_i$, $i=1, \dots, m$.

The idea of the definition is to consider the cone-wise polar dual of both the $b$-fan and the $v$-fan. Since in the definition of a topological fan, the $b$-fan is required to be an ordinary fan (i.e., without any flip-folding phenomenon), extra combinatorial conditions must be imposed on the $b$-fan.

\begin{definition}[Transpolar dual]\label{def:transpolar-dual}
Let $\Delta=(\Sigma,\beta)$ be a complete nonsingular topological fan
of dimension two, with $\beta_i=(b_i,v_i)$ and $c_i=0$.
Label the rays counterclockwise in the $b$-fan, with indices modulo $m$. 

Put $M=\operatorname{Hom}(\mathbb Z^2,\mathbb Z)$, and define
$p_i\in M_{\mathbb R}$ and $u_i\in M$ by
\begin{equation}\label{eq:transpolar-local-pairing}
\begin{aligned}
\langle p_i,b_i\rangle&=\langle p_i,b_{i+1}\rangle=1,\\
\langle u_i,v_i\rangle&=\langle u_i,v_{i+1}\rangle=1.
\end{aligned}
\end{equation}

Assume that $\Delta$ satisfies the following conditions:

(1) $\langle p_i, b_j\rangle \leq 1$, for all $i,j$;

(2) $p_{i-1} = p_i$ if and only if $u_{i-1}=u_i$. Whenever this holds, there is $b_{i-1}+b_{i+1}=2b_i$ and $v_{i-1}+v_{i+1}=2v_i$.

Now subdivide each directed segment
$[u_{i-1},u_i]$ at all its lattice points, and choose a subdivision of
$[p_{i-1},p_i]$ into the same number of nondegenerate subsegments.
Pair the subdivision vertices in order, identifying shared endpoints
of successive segments, to obtain a cyclic list
$(b_j^\wtd,v_j^\wtd)_{j=1}^r$.

Let $\Sigma^\wtd$ be the augmented cycle on $\{1,\ldots,r\}$,
with edges joining consecutive indices. The complete nonsingular
topological fan
\[
\Delta^{\!\wtd}=(\Sigma^\wtd,\beta^\wtd),
\qquad
\beta_j^\wtd=(b_j^\wtd,v_j^\wtd),
\qquad c_j^\wtd=0,
\]
is called a \emph{transpolar dual} of $\Delta$, and
$(\Delta,\Delta^{\!\wtd})$ a \emph{transpolar pair}.
\end{definition}

We briefly explain the motivation behind these two conditions. The first condition is used to ensure that the cone-wise dual of the $b$-fan is still an ordinary fan, i.e., without any flip-folding phenomenon. It is equivalent to say that the region bounded by the broken-line obtained by connecting the primitive ray generators $b_1, \dots, b_m, b_1$ cyclically is a convex polytope. Note that we do not require all $b_i$'s to be vertices of this polytope. Indeed, some of the $b_i$'s may be collinear.

The second condition concerns the indices at which a dual edge collapses to a point. By (6.1), $p_{i-1}=p_i$ precisely when $b_{i-1},b_i,b_{i+1}$ are collinear, and the same holds on the $v$-side. The two dual edges must collapse at the same indices if their subdivisions are to be paired in cyclic order. At such an index, the two steps through $v_i$ have lattice length one by non-singularity. The midpoint relation makes them run in the same direction, so subdividing $[v_{i-1},v_{i+1}]$ at its lattice points recovers $v_i$. The relation for $b_i$ prescribes the corresponding equal spacing on the real edge.

\begin{theorem}\label{thm:transpolar-chern-duality}
Let $(\Delta,\Delta^{\!\wtd})$ be a transpolar pair as in
Definition~\ref{def:transpolar-dual}.
Let $c_k$ and $c_k^\wtd$ denote the Chern classes of the stable
complex structures determined by the defining omniorientations of
$X_\Delta$ and $X_{\Delta^{\!\wtd}}$, respectively.
Then the Chern numbers satisfy
\[
c_1^2=c_2^\wtd,
\qquad
c_2=(c_1^\wtd)^2.
\]
\end{theorem}

\begin{proof}
We evaluate degree-four classes on the respective fundamental classes.
Put $a_i=D_iD_{i+1}$ and $d_i=D_i^2$. By (2.5),
$a_i=\det(v_i,v_{i+1})\in\{\pm1\}$. Since
$c(X_\Delta)=\prod_i(1+D_i)$, we have
\[
c_2=\sum_i a_i,
\qquad
c_1^2=\sum_i(d_i+2a_i).
\]
Pairing (2.6) with $u_{i-1}$ gives
$\langle u_{i-1},v_{i+1}\rangle=-(a_{i-1}+d_i)/a_i$.
Computing in the basis dual to $(v_i,v_{i+1})$ and using $a_i^2=1$,
we recover the identity of Higashitani and Masuda~\cite{HigashitaniMasuda:2017}*{(2.4)}
\[
\det(u_{i-1},u_i)
=\frac{1-\langle u_{i-1},v_{i+1}\rangle}{a_i}
=d_i+a_{i-1}+a_i.
\]
Summing over $i$, we conclude that
\begin{equation}\label{eq:chern-support-determinants}
c_1^2=\sum_i\det(u_{i-1},u_i).
\end{equation}

Write $w_j=v_j^\wtd$, with indices modulo $r$.
Subdividing a directed segment preserves the sum of the determinants
of consecutive endpoints. Therefore
\[
c_2^\wtd
=\sum_{j=1}^r\det(w_j,w_{j+1})
=\sum_{i=1}^m\det(u_{i-1},u_i)
=c_1^2.
\]

For the second identity, let $q_j\in\mathbb Z^2$ be determined by
\[
\langle w_j,q_j\rangle=\langle w_{j+1},q_j\rangle=1.
\]
If $[w_j,w_{j+1}]$ is a subsegment of $[u_{i-1},u_i]$, then both
endpoints pair to $1$ with $v_i$, so $q_j=v_i$.
Thus the cyclic sequence $(q_j)$ consists of $v_1,\ldots,v_m$,
with each $v_i$ repeated $L_i$ times, where $L_i$ is the lattice length of $[u_{i-1},u_i]$.
Repetitions contribute zero to the determinant sum. If $s,t$ are consecutive in the cyclic list of indices with $L_i>0$, the midpoint condition makes $v_s,\ldots,v_t$ an arithmetic progression. Hence $\sum_{i=s}^{t-1}\det(v_i,v_{i+1})=\det(v_s,v_t)$, accounting also for the omitted vectors.
The calculation leading to \eqref{eq:chern-support-determinants}
applies to any cyclic unimodular sequence, even when consecutive
support vectors coincide. Applying it to $(w_j)$, we obtain
\[
(c_1^\wtd)^2
=\sum_{j=1}^r\det(q_{j-1},q_j)
=\sum_{i=1}^m\det(v_i,v_{i+1})
=c_2.\qedhere
\]
\end{proof}

\begin{remark}
Each $\Delta_v$-multifan and its transpolar image as specified above precisely correspond to the face-(multi)fan over a ``(generalized) legal loop'' and its ``dual'' as defined in Ref.~\cite{rP+RV-12}. The above discussion thus finds TTMs to provide concrete spaces with $(\CS)^n$-action underlying the various (combinatorial and otherwise) results of Ref.~\cite{rP+RV-12}.
\end{remark}

\begin{appendix}
\section{Surgery Sequence Examples}
Consider the TTM, $\Tw\IP^2$, specified by the topological fan $\Delta(\Tw\IP^2)$:
\begin{equation}
(\Delta_b,\Delta_v) \,{=}\,
 \Big\lgroup\!\Big(\!\pM{1\\[1pt]0}\!,\pM{0\\[1pt]1}\!,\pM{-1\\-1}\!\Big),
 \Big(\!\pM{1\\[1pt]0}\!,\pM{0\\[1pt]1}\!,\pM{1\\[1pt]1}\!\Big)\!\Big\rgroup\!
 =~
\vC{\begin{tikzpicture}[thick, scale=.7]
     \path[use as bounding box](-1.2,-1.5)--(3.5,1.3);
     \path(-1.25,0)node{$\left\lgroup\rule{0pt}{11mm}\right.$};
     \fill[yellow, opacity=.9](1,0)--(0,1)--(-1,-1)--cycle;
      \draw[blue, very thick, midarrow=stealth](1,0)--(0,1);
      \draw[blue, very thick, midarrow=stealth](0,1)--(-1,-1);
      \draw[blue, very thick, midarrow=stealth](-1,-1)--(1,0);
      \draw[-stealth](0,0)--(1,0)node[above=-1pt, xshift=2pt]{\fnS$b_1$};
      \draw[-stealth](0,0)--(0,1)node[left=-1pt]{\fnS$b_2$};
      \draw[-stealth](0,0)--(-1,-1)node[below right=-2pt]{\fnS$b_3$};
     \filldraw[fill=white](0,0)circle(.5mm);
     \fill(1,0)circle(.7mm); \fill(0,1)circle(.7mm); \fill(-1,-1)circle(.7mm); 
     \begin{scope}[xshift=2cm]
     \path(-.5,0)node{\LARGE,};
     \fill[red!75, opacity=.9](0,0)--(0,1)--(1,1)--(1,0)--cycle;
      \draw[Rouge, very thick, midarrow=stealth](0,1)--(1,1);
      \draw[Rouge, very thick, midarrow=stealth](1,1)--(1,0);
      \filldraw[thin, fill=Rouge](1,1)circle(.7mm); 
      \draw[-stealth](0,0)--(1,1)node[right=-1pt]{\fnS$v_3$};
     \fill[yellow, opacity=.9](0,0)--(1,0)--(0,1)--cycle;
      \draw[blue, very thick, midarrow=stealth](1,0)--(0,1);
      \draw[-stealth](0,0)--(1,0)node[right=-1pt]{\fnS$v_1$};
      \draw[-stealth](0,0)--(0,1)node[left=-1pt]{\fnS$v_2$};
     \filldraw[fill=white](0,0)circle(.5mm);
     \fill(1,0)circle(.7mm); \fill(0,1)circle(.7mm);
     \path(1.7,0)node{$\left.\rule{0pt}{11mm}\right\rgroup$};
     \end{scope}
\end{tikzpicture}}
 \label{e:twP2}
\end{equation}
where $\Delta_v$ is flip-folded and in fact has a vanishing winding number, $w(\Delta_v)=0$, 
so $\mathrm{Td}(\Tw\IP^2)=0$. Since $N_-(\Delta_v)=2$, $\Tw\IP^2$ is almost complex by Theorem~\ref{T:even=acs}.
On the $v$-fan side, the operations of Definition~\ref{D:Bo} give a sequence of generalized blow-ups and blow-downs from $\Delta_v(\Tw\IP^2)$ to the standard $\IP^2$-fan. One such sequence is given as follows:
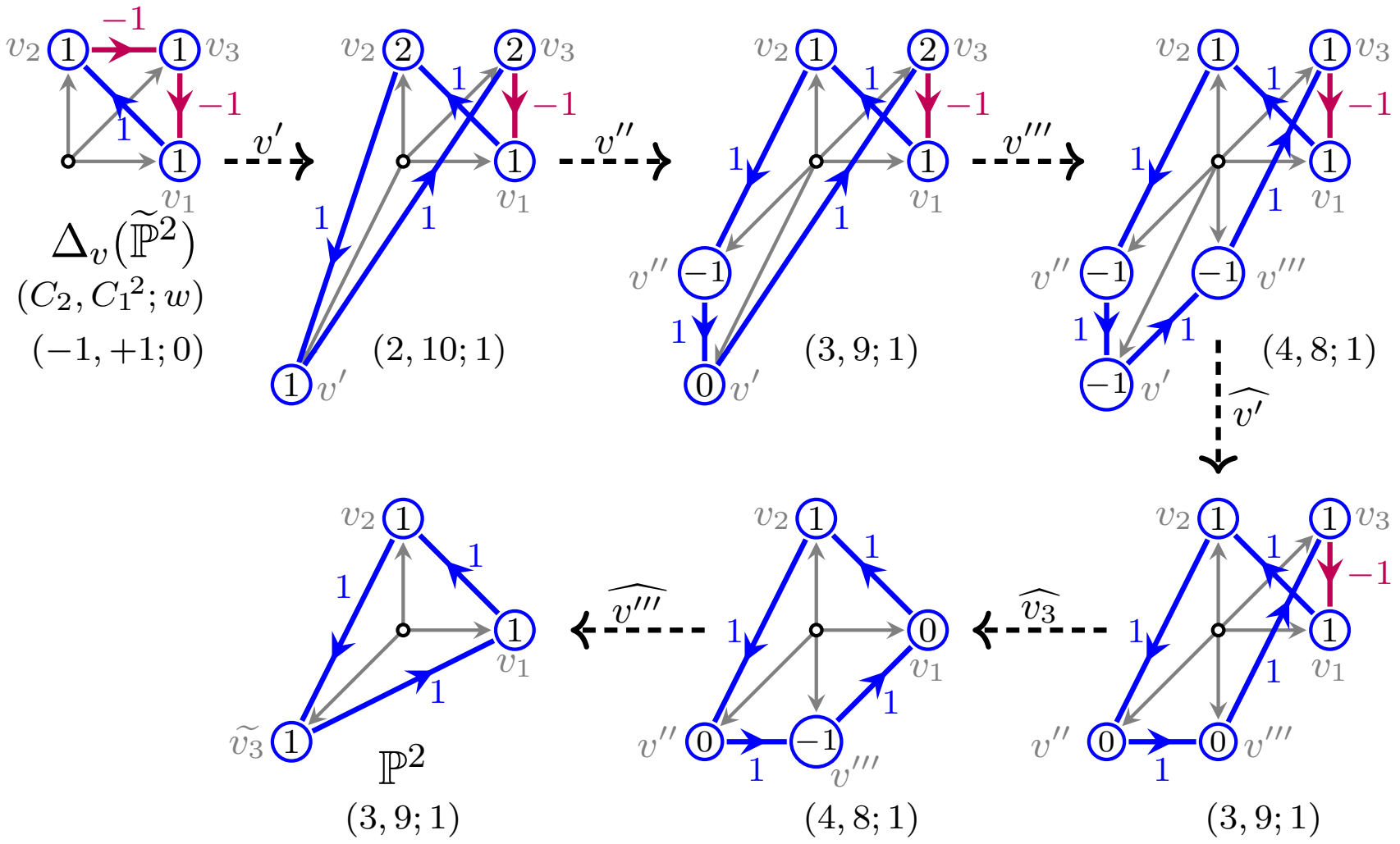
\begin{equation}
\mkern-30mu
\vC{\begin{tikzpicture}
     [thick, every node/.style={inner sep=.75, outer sep=1pt}, scale=.9]
     \path[use as bounding box](-.5,-6.1)--(11,1.4);
     \node[circle, draw=blue, fill=white](v1) at(1,0) {\scS$1$};
     \node[circle, draw=blue, fill=white](v2) at(0,1) {\scS$1$};
     \node[circle, draw=blue, fill=white](v3) at(1,1) {\scS$1$};
     \draw[gray, thick, -stealth](0,0)--(v1)node[below=5pt]{\fnS$v_1$};
     \draw[gray, thick, -stealth](0,0)--(v2)node[left=4pt]{\fnS$v_2$};
     \draw[gray, thick, -stealth](0,0)--(v3)node[right=4pt]{\fnS$v_3$};
     \filldraw[fill=white](0,0)circle(.5mm);
     \draw[blue, very thick, midarrow=stealth](v1)--node
         [below=1pt]{\scS$1$}(v2);
     \draw[Rouge, very thick, midarrow=stealth](v2)--node
         [above=2pt]{\scS$-1$}(v3);
     \draw[Rouge, very thick, midarrow=stealth](v3)--node
         [right=2pt]{\scS$-1$}(v1);
     \path(.5,-.7)node{$\Delta_v(\Tw{\IP}^2)$};
     \path(1.3,-1.2)node[left]{\scS$(C_2,C_1\!^2;w)$};
     \path(1.3,-1.7)node[left]{\scS$({-}1,{+}1;0)$};
     \draw[very thick, densely dashed, ->](1.4,0)--node[above]
         {\fnS$v'$}++(.8,0);
    \begin{scope}[xshift=3cm]
     \node[circle, draw=blue, fill=white](v1) at(1,0) {\scS$1$};
     \node[circle, draw=blue, fill=white](v2) at(0,1) {\scS$2$};
     \node[circle, draw=blue, fill=white](v23) at(-1,-2) {\scS$1$};
     \node[circle, draw=blue, fill=white](v3) at(1,1) {\scS$2$};
     \draw[gray, thick, -stealth](0,0)--(v1)node[below=5pt]{\fnS$v_1$};
     \draw[gray, thick, -stealth](0,0)--(v2)node[left=4pt]{\fnS$v_2$};
     \draw[gray, thick, -stealth](0,0)--(v3)node[right=4pt]{\fnS$v_3$};
     \draw[gray, thick, -stealth](0,0)--(v23)node[right=4pt]{\fnS$v'$};
     \filldraw[fill=white](0,0)circle(.5mm);
     \draw[blue, very thick, midarrow=stealth](v1)--node
         [above=2pt]{\scS$1$}(v2);
     \draw[blue, very thick, midarrow=stealth](v2)--node
         [left=2pt]{\scS$1$}(v23);
     \draw[blue, very thick, midarrow=stealth](v23)--node
         [right=2pt]{\scS$1$}(v3);
     \draw[Rouge, very thick, midarrow=stealth](v3)--node
         [right=2pt]{\scS$-1$}(v1);
     \path(1,-1.7)node[left]{\scS$(2,10;1)$};
     \draw[very thick, densely dashed, ->](1.4,0)--node[above]
         {\fnS$v''$}++(1,0);
    \end{scope}
    \begin{scope}[xshift=67mm]
     \node[circle, draw=blue, fill=white](v1) at(1,0) {\scS$1$};
     \node[circle, draw=blue, fill=white](v2) at(0,1) {\scS$1$};
     \node[circle, draw=blue, fill=white, inner sep=0](v223) at(-1,-1)
         {\tiny$-1$};
     \node[circle, draw=blue, fill=white](v23) at(-1,-2) {\scS$0$};
     \node[circle, draw=blue, fill=white](v3) at(1,1) {\scS$2$};
     \draw[gray, thick, -stealth](0,0)--(v1)node[below=5pt]{\fnS$v_1$};
     \draw[gray, thick, -stealth](0,0)--(v2)node[left=4pt]{\fnS$v_2$};
     \draw[gray, thick, -stealth](0,0)--(v3)node[right=4pt]{\fnS$v_3$};
     \draw[gray, thick, -stealth](0,0)--(v23)node[right=4pt]{\fnS$v'$};
     \draw[gray, thick, -stealth](0,0)--(v223)node[left=6pt]{\fnS$v''$};
     \filldraw[fill=white](0,0)circle(.5mm);
     \draw[blue, very thick, midarrow=stealth](v1)--node
         [above=2pt]{\scS$1$}(v2);
     \draw[blue, very thick, midarrow=stealth](v2)--node
         [left=2pt]{\scS$1$}(v223);
     \draw[blue, very thick, midarrow=stealth](v223)--node
         [left=2pt]{\scS$1$}(v23);
     \draw[blue, very thick, midarrow=stealth](v23)--node
         [right=2pt]{\scS$1$}(v3);
     \draw[Rouge, very thick, midarrow=stealth](v3)--node
         [right=2pt]{\scS$-1$}(v1);
     \path(1,-1.7)node[left]{\scS$(3,9;1)$};
     \draw[very thick, densely dashed, ->](1.4,0)--node[above]
         {\fnS$v'''$}++(1,0);
    \end{scope}
    \begin{scope}[xshift=103mm]
     \node[circle, draw=blue, fill=white](v1) at(1,0) {\scS$1$};
     \node[circle, draw=blue, fill=white](v2) at(0,1) {\scS$1$};
     \node[circle, draw=blue, fill=white, inner sep=0](v223) at(-1,-1) 
         {\tiny$-1$};
     \node[circle, draw=blue, fill=white, inner sep=0](v23) at(-1,-2) 
         {\tiny$-1$};
     \node[circle, draw=blue, fill=white, inner sep=0](v233) at(0,-1) 
         {\tiny$-1$};
     \node[circle, draw=blue, fill=white](v3) at(1,1) {\scS$1$};
     \draw[gray, thick, -stealth](0,0)--(v1)node[below=5pt]{\fnS$v_1$};
     \draw[gray, thick, -stealth](0,0)--(v2)node[left=4pt]{\fnS$v_2$};
     \draw[gray, thick, -stealth](0,0)--(v3)node[right=4pt]{\fnS$v_3$};
     \draw[gray, thick, -stealth](0,0)--(v23)node[right=6pt]{\fnS$v'$};
     \draw[gray, thick, -stealth](0,0)--(v223)node[left=6pt]{\fnS$v''$};
     \draw[gray, thick, -stealth](0,0)--(v233)node[right=7pt]{\fnS$v'''$};
     \filldraw[fill=white](0,0)circle(.5mm);
     \draw[blue, very thick, midarrow=stealth](v1)--node
         [above=2pt]{\scS$1$}(v2);
     \draw[blue, very thick, midarrow=stealth](v2)--node
         [left=2pt]{\scS$1$}(v223);
     \draw[blue, very thick, midarrow=stealth](v223)--node
         [left=2pt]{\scS$1$}(v23);
     \draw[blue, very thick, midarrow=stealth](v23)--node
         [right=2pt]{\scS$1$}(v233);
     \draw[blue, very thick, midarrow=stealth](v233)--node
         [below=5pt]{\scS$1$}(v3);
     \draw[Rouge, very thick, midarrow=stealth](v3)--node
         [right=2pt]{\scS$-1$}(v1);
     \path(1.5,-1.7)node[left]{\scS$(4,8;1)$};
     \draw[very thick, densely dashed, ->](0,-1.6)--node[right]
         {\fnS$\Ht{\,v'\,}$}++(0,-1.2);
    \end{scope}
    \begin{scope}[xshift=103mm, yshift=-42mm]
     \node[circle, draw=blue, fill=white](v1) at(1,0) {\scS$1$};
     \node[circle, draw=blue, fill=white](v2) at(0,1) {\scS$1$};
     \node[circle, draw=blue, fill=white](v223) at(-1,-1) {\tiny$0$};
     \node[circle, draw=blue, fill=white](v233) at(0,-1) {\tiny$0$};
     \node[circle, draw=blue, fill=white](v3) at(1,1) {\scS$1$};
     \draw[gray, thick, -stealth](0,0)--(v1)node[below=5pt]{\fnS$v_1$};
     \draw[gray, thick, -stealth](0,0)--(v2)node[left=4pt]{\fnS$v_2$};
     \draw[gray, thick, -stealth](0,0)--(v3)node[right=4pt]{\fnS$v_3$};
     \draw[gray, thick, -stealth](0,0)--(v223)node[left=6pt]{\fnS$v''$};
     \draw[gray, thick, -stealth](0,0)--(v233)node[right=4pt]{\fnS$v'''$};
     \filldraw[fill=white](0,0)circle(.5mm);
     \draw[blue, very thick, midarrow=stealth](v1)--node
         [above=2pt]{\scS$1$}(v2);
     \draw[blue, very thick, midarrow=stealth](v2)--node
         [left=2pt]{\scS$1$}(v223);
     \draw[blue, very thick, midarrow=stealth](v223)--node
         [below=2pt]{\scS$1$}(v233);
     \draw[blue, very thick, midarrow=stealth](v233)--node
         [below=5pt]{\scS$1$}(v3);
     \draw[Rouge, very thick, midarrow=stealth](v3)--node
         [right=2pt]{\scS$-1$}(v1);
     \path(1,-1.7)node[left]{\scS$(3,9;1)$};
     \draw[very thick, densely dashed, ->](-1,0)--node[above]
         {\fnS$\Ht{\,v_3\,}$}++(-1.2,0);
    \end{scope}
    \begin{scope}[xshift=67mm, yshift=-42mm]
     \node[circle, draw=blue, fill=white](v1) at(1,0) {\scS$0$};
     \node[circle, draw=blue, fill=white](v2) at(0,1) {\scS$1$};
     \node[circle, draw=blue, fill=white](v223) at(-1,-1) {\tiny$0$};
     \node[circle, draw=blue, fill=white, inner sep=0](v233) at(0,-1) 
         {\tiny$-1$};
     \draw[gray, thick, -stealth](0,0)--(v1)node[below=5pt]{\fnS$v_1$};
     \draw[gray, thick, -stealth](0,0)--(v2)node[left=4pt]{\fnS$v_2$};
     \draw[gray, thick, -stealth](0,0)--(v223)node[left=4pt]{\fnS$v''$};
     \draw[gray, thick, -stealth](0,0)--(v233)node[below right=2pt]
         {\fnS$v'''$};
     \filldraw[fill=white](0,0)circle(.5mm);
     \draw[blue, very thick, midarrow=stealth](v1)--node
         [above=2pt]{\scS$1$}(v2);
     \draw[blue, very thick, midarrow=stealth](v2)--node
         [left=2pt]{\scS$1$}(v223);
     \draw[blue, very thick, midarrow=stealth](v223)--node
         [below=2pt]{\scS$1$}(v233);
     \draw[blue, very thick, midarrow=stealth](v233)--node
         [below right=0pt]{\scS$1$}(v1);
     \path(1,-1.7)node[left]{\scS$(4,8;1)$};
     \draw[very thick, densely dashed, ->](-1,0)--node[above]
         {\fnS$\Ht{\,v'''\,}$}++(-1.2,0);
    \end{scope}
    \begin{scope}[xshift=3cm, yshift=-42mm]
     \node[circle, draw=blue, fill=white](v1) at(1,0) {\scS$1$};
     \node[circle, draw=blue, fill=white](v2) at(0,1) {\scS$1$};
     \node[circle, draw=blue, fill=white](v3) at(-1,-1) {\scS$1$};
     \draw[gray, thick, -stealth](0,0)--(v1)node[below=4pt]{\fnS$v_1$};
     \draw[gray, thick, -stealth](0,0)--(v2)node[left=4pt]{\fnS$v_2$};
     \draw[gray, thick, -stealth](0,0)--(v3)node[left=4pt]{\fnS$\Tw{v_3}$};
     \filldraw[fill=white](0,0)circle(.5mm);
     \draw[blue, very thick, midarrow=stealth](v1)--node
         [above right=0pt]{\scS$1$}(v2);
     \draw[blue, very thick, midarrow=stealth](v2)--node
         [left=-3pt, yshift=10pt]{\scS$1$}(v3);
     \draw[blue, very thick, midarrow=stealth](v3)--node
         [below=-3pt, xshift=8pt]{\scS$1$}(v1);
     \path(0,-1.2)node{$\IP^2$};
     \path(0,-1.7)node{\scS$(3,9;1)$};
    \end{scope}
\end{tikzpicture}}
 \label{e:vSeq}
\end{equation}
where the self-intersection numbers are circled and mutual intersection numbers label the connecting edges.
 The first three operations are generalized blow-ups on the $v$-fan side, introducing $v'$, $v''$ and $v'''$ with exceptional self-intersections $+1$, $-1$ and $-1$, respectively:
\begin{equation}
\begin{gathered}
  v'   \coeq {-}(v_2{+}v_3)=\pM{-1\\-2},\qquad
  v''  \coeq (v_2{+}v')=\pM{-1\\-1},\\ 
  \text{and}\qquad
  v''' \coeq (v'{+}v_3)=\pM{~~0\\-1}.
\end{gathered}
 \label{e:v'+}
\end{equation}
The subsequent three operations are generalized blow-downs on the $v$-fan side, where the 1-cone indicated in the arrow label is removed from the (multi)fan, leaving the two remaining generators of the two adjacent 2-cones to span the resulting (un-subdivided) 2-cone. For example,
\begin{equation}
  (v'',v')\sqcup_{v'}(v',v''')
   \begin{tikzpicture}\path[use as bounding box](-.15,-.1)--(.75,-.1);
     \draw[thick, densely dashed, ->](0,0)--node[above]
         {\scS$\Ht{\,v'\,}$}++(.6,0);
   \end{tikzpicture}
  (v'',v''')
\end{equation}
 Along this path, the (multi)fan winding number, $w=\mathrm{Td}$, changes only in the first step, then remains constant; similarly, the initial five multifans are flip-folded, while the last two are ordinary, plain fans.

\begin{figure}[htbp]
\centering
\begin{tikzpicture}[thick, scale=.9]
     \path[use as bounding box](-1,-11.2)--(11,1.2);
     \foreach\x in{-1,...,1}\foreach\y in{-3,...,1}
      \fill[gray](\x,\y)circle(.3mm);
     \fill[red, opacity=.3](0,0)--(1,0)--(-1,-3);
     \draw[blue](1,0)--(0,1)--(-1,-3)--cycle;
     \draw[-stealth](0,0)--(1,0)node[above]{\scS$b_1$};
     \draw[-stealth](0,0)--(0,1)node[left]{\scS$b_2$};
     \draw[-stealth](0,0)--(-1,-3)node[right]{\scS$b_3$};
     \filldraw[fill=white](0,0)circle(.5mm);
     \draw[very thick, densely dashed, ->](1.3,0)--node[above]
         {\scS$b'$}++(1,0);
     \path(.5,-2.5)node{$\Delta_b(\Tw{\IP}^2)$};
     \begin{scope}[xshift=3cm]
     \foreach\x in{-1,...,1}\foreach\y in{-3,...,1}
      \fill[gray](\x,\y)circle(.3mm);
     \fill[red, opacity=.3](0,0)--(1,0)--(-1,-3);
     \draw[blue](1,0)--(0,1)--(-1,-2)--(-1,-3)--cycle;
     \draw[-stealth](0,0)--(1,0)node[above]{\scS$b_1$};
     \draw[-stealth](0,0)--(0,1)node[left]{\scS$b_2$};
     \draw[-stealth](0,0)--(-1,-2)node[left=-2pt]{\scS$b'$};
     \draw[-stealth](0,0)--(-1,-3)node[right]{\scS$b_3$};
     \filldraw[fill=white](0,0)circle(.5mm);
     \draw[very thick, densely dashed, ->](1.2,0)--node[above]
         {\scS$b''$}++(1,0);
     \end{scope}
     \begin{scope}[xshift=6cm]
     \foreach\x in{-1,...,1}\foreach\y in{-3,...,1}
      \fill[gray](\x,\y)circle(.3mm);
     \fill[red, opacity=.3](0,0)--(1,0)--(-1,-3);
     \draw[blue](1,0)--(0,1)--(-1,-1)--(-1,-3)--cycle;
     \draw[-stealth](0,0)--(1,0)node[above]{\scS$b_1$};
     \draw[-stealth](0,0)--(0,1)node[left]{\scS$b_2$};
     \draw[-stealth](0,0)--(-1,-1)node[left=-2pt]{\scS$b''$};
     \draw[-stealth](0,0)--(-1,-2)node[left=-2pt]{\scS$b'$};
     \draw[-stealth](0,0)--(-1,-3)node[right]{\scS$b_3$};
     \filldraw[fill=white](0,0)circle(.5mm);
     \draw[very thick, densely dashed, ->](1.3,0)--node[above]
         {\scS$b'''$}++(1.6,0);
     \end{scope}
     \begin{scope}[xshift=10cm]
     \foreach\x in{-2,...,1}\foreach\y in{-5,...,1}
      \fill[gray](\x,\y)circle(.3mm);
     \fill[red, opacity=.3](0,0)--(1,0)--(-1,-3);
     \draw[blue](1,0)--(0,1)--(-1,-1)--(-1,-2)--(-2,-5)--(-1,-3)--cycle;
     \draw[-stealth](0,0)--(1,0)node[above]{\scS$b_1$};
     \draw[-stealth](0,0)--(0,1)node[left]{\scS$b_2$};
     \draw[-stealth](0,0)--(-1,-1)node[left=-2pt]{\scS$b''$};
     \draw[-stealth](0,0)--(-1,-2)node[left=-2pt]{\scS$b'$};
     \draw[-stealth](0,0)--(-2,-5)node[left=-2pt]{\scS$b'''$};
     \draw[-stealth](0,0)--(-1,-3)node[right]{\scS$b_3$};
     \filldraw[fill=white](0,0)circle(.5mm);
     \draw[very thick, densely dashed, ->](0,-2.5)--node[right]
         {\scS$\!\Ht{\,b'\,}$}++(0,-2.2);
     \end{scope}
     \begin{scope}[xshift=10cm, yshift=-6cm]
     \foreach\x in{-2,...,1}\foreach\y in{-5,...,1}
      \fill[gray](\x,\y)circle(.3mm);
     \fill[red, opacity=.3](0,0)--(1,0)--(-1,-3);
     \fill[red, opacity=.3](0,0)--(-1,-1)--(-2,-5);
     \draw[blue](1,0)--(0,1)--(-1,-1)--(-2,-5)--(-1,-3)--cycle;
     \draw[-stealth](0,0)--(1,0)node[above]{\scS$b_1$};
     \draw[-stealth](0,0)--(0,1)node[left]{\scS$b_2$};
     \draw[-stealth](0,0)--(-1,-1)node[left=-2pt]{\scS$b''$};
     \draw[-stealth](0,0)--(-2,-5)node[left=-2pt]{\scS$b'''$};
     \draw[-stealth](0,0)--(-1,-3)node[right]{\scS$b_3$};
     \filldraw[fill=white](0,0)circle(.5mm);
     \draw[very thick, densely dashed, ->](-1.2,0)--node[above]
         {\scS$\Ht{\,b_3\,}$}++(-1.6,0);
     \end{scope}
     \begin{scope}[xshift=6cm, yshift=-6cm]
     \foreach\x in{-2,...,1}\foreach\y in{-5,...,1}
      \fill[gray](\x,\y)circle(.3mm);
     \fill[red, opacity=.3](0,0)--(1,0)--(-2,-5);
     \fill[red, opacity=.3](0,0)--(-1,-1)--(-2,-5);
     \draw[blue](1,0)--(0,1)--(-1,-1)--(-2,-5)--cycle;
     \draw[-stealth](0,0)--(1,0)node[above]{\scS$b_1$};
     \draw[-stealth](0,0)--(0,1)node[left]{\scS$b_2$};
     \draw[-stealth](0,0)--(-1,-1)node[left=-2pt]{\scS$b''$};
     \draw[-stealth](0,0)--(-2,-5)node[left=-2pt]{\scS$b'''$};
     \filldraw[fill=white](0,0)circle(.5mm);
     \draw[very thick, densely dashed, ->](-1.2,0)--node[above]
         {\scS$\Ht{\,b'''\,}$}++(-1.6,0);
     \end{scope}
     \begin{scope}[xshift=2cm, yshift=-6cm]
     \foreach\x in{-1,...,1}\foreach\y in{-1,...,1}
      \fill[gray](\x,\y)circle(.3mm);
     \draw[blue](1,0)--(0,1)--(-1,-1)--cycle;
     \draw[-stealth](0,0)--(1,0)node[above]{\scS$b_1$};
     \draw[-stealth](0,0)--(0,1)node[left]{\scS$b_2$};
     \draw[-stealth](0,0)--(-1,-1)node[left=-2pt]{\scS$b''$};
     \draw[semithick, |->]{(-1,-1)+(0,-.15)}--++(-30:.7)
         node[right=-2pt]{\scS$\Tw{b_3}$};
     \filldraw[fill=white](0,0)circle(.5mm);
     \end{scope}
\end{tikzpicture}
 \caption{A sequence of standard complete $b$-fans matching the sequence of $v$-fans~\eqref{e:vSeq}.}
 \label{f:bSeq}
\end{figure}
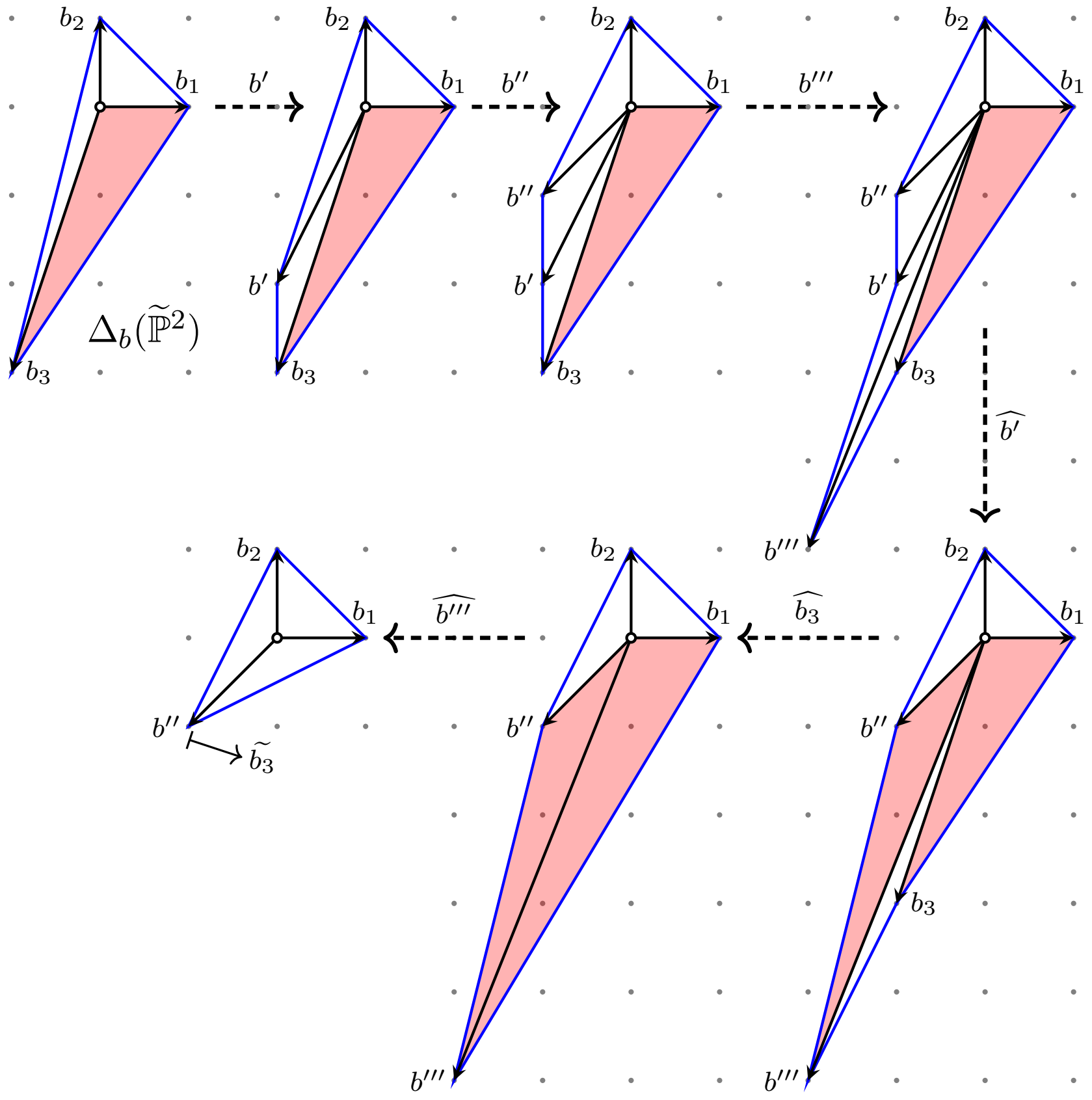

To determine the corresponding $b$-fans for the topological fans, we adapt the relations~\eqref{e:v'+} to the generators of $\Delta_b$ following Definition~\ref{D:Bo}, and compute:
\begin{equation}
  b'\coeq {+}(b_2{+}b_3)  \quad\text{and}\quad
  b''\coeq {+}(b_2{+}b')=(2b_2{+}b_3)\overset{\scriptscriptstyle\rm req}=\pM{-1\\-1},
 \label{e:b'+}
\end{equation}
where ``\,$\overset{\scriptscriptstyle\rm req}=$\,'' indicates that we require $b''$ to be the target $\pM{-1\\-1}$-generator of the standard fan of $\IP^2$. This produces:
\begin{equation}
  b_3=\pM{-1\\-1}-2b_2=\pM{-1\\-3},
\end{equation}
Indeed, this choice results in a sequence of standard complete $b$-fans, some of which turn out to be spanned by non-convex polygons, and most have non-unit 2-cones/facets (shaded pink) in Figure~\ref{f:bSeq}.
The generalized blow-ups and blow-downs on the $v$-fan side are inverse operations. A generalized blow-down of the whole topological fan reverses a generalized blow-up only if $b_k=b_i+b_j$ and $c_k=c_i+c_j$, as in Definition~\ref{D:Bo}. In the examples above all $c$-vectors are zero, but the three deletions in Figure~\ref{f:bSeq} do not satisfy these $b$-relations. The paired sequences \eqref{e:vSeq} and Figure~\ref{f:bSeq} still give generalized blow-ups and blow-downs, since the insertions use $b_k=b_i+b_j$, and each deletion leaves a complete $b$-fan.

Lastly, the so-obtained $\Delta_b(\Tw\IP^2)$, top-left in Figure~\ref{f:bSeq}, is not identical to $\Delta_b$ in~\eqref{e:twP2}, but is its {\em\/regular deformation\/}~\cite{Yu:2011On-}*{Def.~3.1}. Thus, the TTM defined by the 
starting $\Delta_b(\Tw\IP^2)$ fan in Figure~\ref{f:bSeq} and the
starting $\Delta_v(\Tw\IP^2)$ fan in~\eqref{e:vSeq} is, by~\cite{Yu:2011On-}*{Lemma~3.2} and Lemma~\ref{lem-2} above, $(S^1)^2$-equivariantly diffeomorphic to the TTM specified by 
$\Delta(\Tw\IP^2)$ in~\eqref{e:twP2}.

\begin{figure}[htb]
\centering
\begin{tikzpicture}
  [thick, scale=.8, every node/.style={thick, inner sep=.5, outer sep=0}]
  \path[use as bounding box](-2,-5.2)--(13.2,1.5);
  \begin{scope}[yshift=-3cm]
  \node[circle, draw=blue, fill=white](1) at(1,0)   {\scriptsize$3$};
  \node[circle, draw=blue, fill=white](2) at(-1,1) {\scriptsize$1$};
  \node[circle, draw=blue, fill=white](3) at(0,-1)   {\scriptsize$2$};
  \node[circle, draw=blue, fill=white](4) at(1,1)   {\scriptsize$2$};
  \node[circle, draw=blue, fill=white](5) at(-2,-1)   {\scriptsize$1$};
  \draw[gray!50, thick, -stealth](0,0)--(1)node[black,below=5pt]{\fnS$v_1$};
  \draw[gray!50, thick, -stealth](0,0)--(2)node[black,left=5pt]{\fnS$v_2$};
  \draw[gray!50, thick, -stealth](0,0)--(3)node[black,right=5pt]{\fnS$v_3$};
  \draw[gray!50, thick, -stealth](0,0)--(4)node[black,left=5pt]{\fnS$v_4$};
  \draw[gray!50, thick, -stealth](0,0)--(5)node[black,above=5pt]{\fnS$v_5$};
  \draw[blue, thick, midarrow=stealth](1)--node[above=2pt]
      {\scriptsize$1$}(2);
  \draw[blue, thick, midarrow=stealth](2)--node[left=2mm, yshift=2mm]
      {\scriptsize$1$}(3);
  \draw[blue, thick, midarrow=stealth](3)--node[right=-4pt, yshift=-4mm]
      {\scriptsize$1$}(4);
  \draw[blue, thick, midarrow=stealth](4)--node[below=4pt, xshift=-7mm]
      {\scriptsize$1$}(5);
  \draw[blue, thick, midarrow=stealth](5)--node[below=4pt, xshift=-2mm]
      {\scriptsize$1$}(1);
  \filldraw[fill=white, thick](0,0)circle(.5mm);
  \path(-.5,-1.9)node{\parbox{3cm}{\centering\scriptsize%
      $(S^1)^2$-equivariantly\\[-2pt] almost complex$~$}};
  \draw[very thick, densely dashed, ->](1.4,0)--node[above=2pt]
      {\scS$v_4{\to}{-}v_4~$}++(1.9,0);
  \end{scope}
  \begin{scope}[xshift=45mm, yshift=-3cm]
  \node[circle, draw=blue, fill=white](1) at(1,0)   {\scriptsize$3$};
  \node[circle, draw=blue, fill=white](2) at(-1,1) {\scriptsize$1$};
  \node[circle, draw=blue, fill=white](3) at(0,-1)   {\scriptsize$2$};
  \node[circle, draw=blue, fill=white](4) at(-1,-1)   {\scriptsize$2$};
  \node[circle, draw=blue, fill=white](5) at(-2,-1)   {\scriptsize$1$};
  \draw[gray, thick, -stealth](0,0)--(1)node[below=5pt]{\fnS$v_1$};
  \draw[gray, thick, -stealth](0,0)--(2)node[left=5pt]{\fnS$v_2$};
  \draw[gray, thick, -stealth](0,0)--(3)node[right=5pt]{\fnS$v_3$};
  \draw[gray, thick, -stealth](0,0)--(4)node[below=5pt]{\fnS$v_4$};
  \draw[gray, thick, -stealth](0,0)--(5)node[above=5pt]{\fnS$v_5$};
  \draw[blue, thick, midarrow=stealth](1)--node[above=2pt]
      {\scriptsize$1$}(2);
  \draw[blue, thick, midarrow=stealth](2)--node[left=2mm, yshift=2mm]
      {\scriptsize$1$}(3);
  \draw[Rouge, thick, midarrow=stealth](3)--node[below=3pt]
      {\scriptsize$-1$}(4);
  \draw[Rouge, thick, midarrow=stealth](4)--node[below=3pt]
      {\scriptsize$-1$}(5);
  \draw[blue, thick, midarrow=stealth](5)--node[below=4pt, xshift=-2mm]
      {\scriptsize$1$}(1);
  \filldraw[fill=white, thick](0,0)circle(.5mm);
  \path(-.5,-1.9)node{\parbox{3cm}{\centering\scriptsize%
      $(S^1)^2$-equivariantly\\[-2pt] almost complex}};
  \draw[very thick, densely dashed, ->](1.4,0)--node[above=2pt]
      {\scS$\Ht{\,v_5\,}$}++(1,0);
  \end{scope}
  \begin{scope}[xshift=83mm, yshift=-3cm]
  \node[circle, draw=blue, fill=white](1) at(1,0)   {\scriptsize$2$};
  \node[circle, draw=blue, fill=white](2) at(-1,1) {\scriptsize$1$};
  \node[circle, draw=blue, fill=white](3) at(0,-1)   {\scriptsize$2$};
  \node[circle, draw=blue, fill=white](4) at(-1,-1)   {\scriptsize$1$};
  \draw[gray!50, thick, -stealth](0,0)--(1)node[black,below=5pt]{\fnS$v_1$};
  \draw[gray!50, thick, -stealth](0,0)--(2)node[black,left=5pt]{\fnS$v_2$};
  \draw[gray!50, thick, -stealth](0,0)--(3)node[black,right=5pt]{\fnS$v_3$};
  \draw[gray!50, thick, -stealth](0,0)--(4)node[black,left=5pt]{\fnS$v_4$};
  \draw[blue, thick, midarrow=stealth](1)--node[above=2pt]
      {\scriptsize$1$}(2);
  \draw[blue, thick, midarrow=stealth](2)--node[left=2mm, yshift=2mm]
      {\scriptsize$1$}(3);
  \draw[Rouge, thick, midarrow=stealth](3)--node[below=3pt]
      {\scriptsize$-1$}(4);
  \draw[blue, thick, midarrow=stealth](4)--node[right=6pt, yshift=-2pt]
      {\scriptsize$1$}(1);
  \filldraw[fill=white, thick](0,0)circle(.5mm);
  \path(0,-1.9)node{\parbox[t]{22mm}{\centering\scriptsize%
      not\\[-2pt] almost complex}};
  \draw[very thick, densely dashed, ->](1.5,0)--node[above=2pt]
      {\scS$\Ht{\,v_4\,}$}++(1,0);
  \end{scope}
  \begin{scope}[xshift=12cm, yshift=-3cm]
  \node[circle, draw=blue, fill=white](1) at(1,0)   {\scriptsize$1$};
  \node[circle, draw=blue, fill=white](2) at(-1,1) {\scriptsize$1$};
  \node[circle, draw=blue, fill=white](3) at(0,-1)   {\scriptsize$1$};
  \draw[gray!50, thick, -stealth](0,0)--(1)node[black,below=5pt]{\fnS$v_1$};
  \draw[gray!50, thick, -stealth](0,0)--(2)node[black,left=5pt]{\fnS$v_2$};
  \draw[gray!50, thick, -stealth](0,0)--(3)node[black,right=5pt]{\fnS$v_3$};
  \draw[blue, thick, midarrow=stealth](1)--node[above=2pt]
      {\scriptsize$1$}(2);
  \draw[blue, thick, midarrow=stealth](2)--node[left=2mm, yshift=2mm]
      {\scriptsize$1$}(3);
  \draw[blue, thick, midarrow=stealth](3)--node[below right=2pt]
      {\scriptsize$1$}(1);
  \path(0,-1.9)node{\parbox{3cm}{\centering\scriptsize%
      $(\CS)^2$-equivariantly\\[-2pt] complex, $\IP^2$}};
  \filldraw[fill=white, thick](0,0)circle(.5mm);
  \end{scope}
  \begin{scope}
  \foreach\x in{-1,...,2}\foreach\y in{-1,...,1}
   \fill[gray](\x,\y)circle(.3mm);
  \draw[blue](1,0)--(-1,1)--(0,-1)--(1,-1)--(2,-1)--cycle;
  \draw[-stealth](0,0)--(1,0)node[above=2pt]{\scS$b_1$};
  \draw[-stealth](0,0)--(-1,1)node[left=2pt]{\scS$b_2$};
  \draw[-stealth](0,0)--(0,-1)node[left=2pt]{\scS$b_3$};
  \draw[-stealth](0,0)--(1,-1)node[below=2pt]{\scS$b_4$};
  \draw[-stealth](0,0)--(2,-1)node[below=2pt]{\scS$b_5$};
  \filldraw[fill=white](0,0)circle(.5mm);
  \draw[thick, double](1.4,0)--++(1.9,0);
  \end{scope}
  \begin{scope}[xshift=45mm]
  \foreach\x in{-1,...,2}\foreach\y in{-1,...,1}
   \fill[gray](\x,\y)circle(.3mm);
  \draw[blue](1,0)--(-1,1)--(0,-1)--(1,-1)--(2,-1)--cycle;
  \draw[-stealth](0,0)--(1,0)node[above=2pt]{\scS$b_1$};
  \draw[-stealth](0,0)--(-1,1)node[left=2pt]{\scS$b_2$};
  \draw[-stealth](0,0)--(0,-1)node[left=2pt]{\scS$b_3$};
  \draw[-stealth](0,0)--(1,-1)node[below=2pt]{\scS$b_4$};
  \draw[-stealth](0,0)--(2,-1)node[below=2pt]{\scS$b_5$};
  \filldraw[fill=white](0,0)circle(.5mm);
  \draw[very thick, densely dashed, ->](1.5,0)--node[above=2pt]
      {\scS$\Ht{\,b_5\,}$}++(1,0);
  \end{scope}
  \begin{scope}[xshift=83mm]
  \foreach\x in{-1,...,1}\foreach\y in{-1,...,1}
   \fill[gray](\x,\y)circle(.3mm);
  \draw[blue](1,0)--(-1,1)--(0,-1)--(1,-1)--cycle;
  \draw[-stealth](0,0)--(1,0)node[above=2pt]{\scS$b_1$};
  \draw[-stealth](0,0)--(-1,1)node[left=2pt]{\scS$b_2$};
  \draw[-stealth](0,0)--(0,-1)node[left=2pt]{\scS$b_3$};
  \draw[-stealth](0,0)--(1,-1)node[right=2pt]{\scS$b_4$};
  \filldraw[fill=white](0,0)circle(.5mm);
  \draw[very thick, densely dashed, ->](1.5,0)--node[above=2pt]
      {\scS$\Ht{\,b_4\,}$}++(1,0);
  \end{scope}
  \begin{scope}[xshift=12cm]
  \foreach\x in{-1,...,1}\foreach\y in{-1,...,1}
   \fill[gray](\x,\y)circle(.3mm);
  \draw[blue](1,0)--(-1,1)--(0,-1)--cycle;
  \draw[-stealth](0,0)--(1,0)node[above=2pt]{\scS$b_1$};
  \draw[-stealth](0,0)--(-1,1)node[left=2pt]{\scS$b_2$};
  \draw[-stealth](0,0)--(0,-1)node[left=2pt]{\scS$b_3$};
  \filldraw[fill=white](0,0)circle(.5mm);
  \end{scope}
\end{tikzpicture}
\caption{A sign change followed by two generalized blow-downs connecting a TTM with Todd genus 2 (far left) to the standard $\IP^2$ (far right).}
 \label{f:5star}
\end{figure}
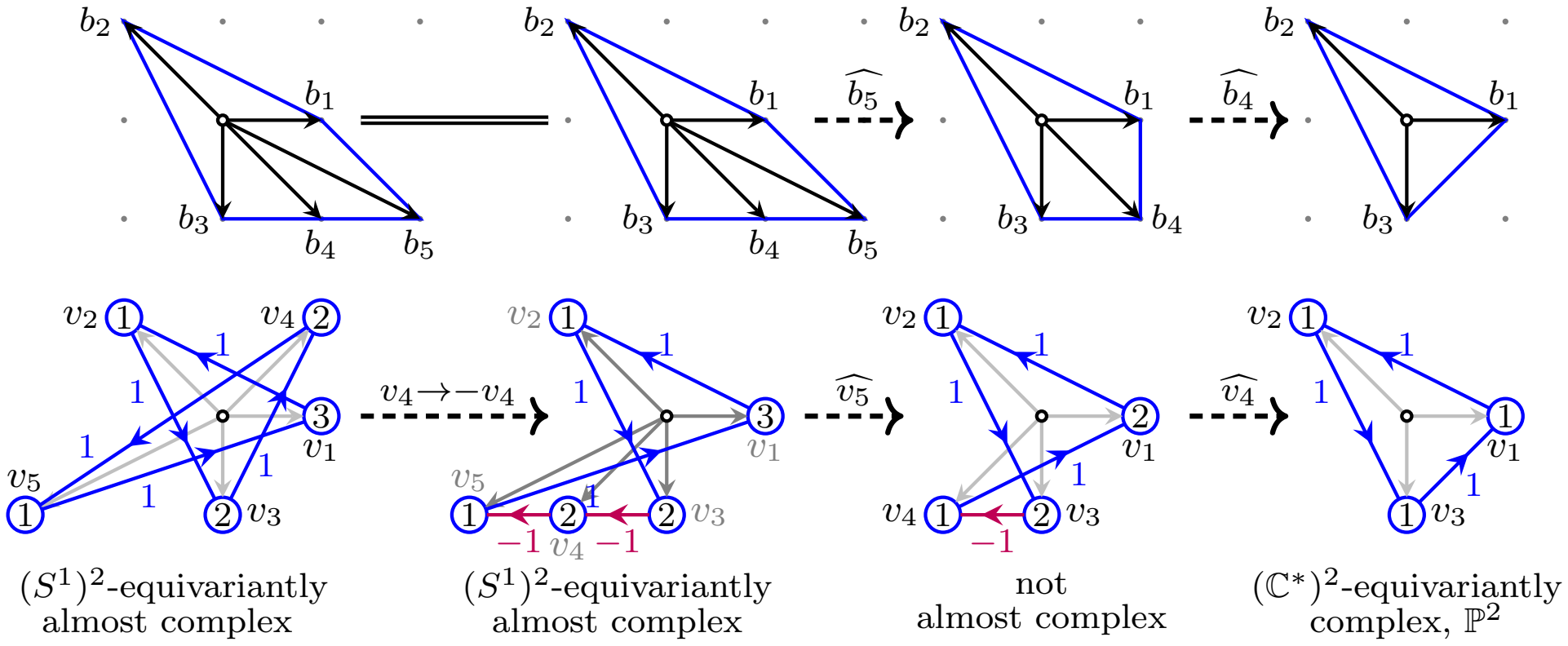

The double-winding $\Delta_v$ example from~\cite{Hattori:2003The}*{Fig.\:1} relates to the standard $\IP^2$-fan by a sign change followed by two generalized blow-downs, providing a sequence in Figure~\ref{f:5star} that illustrates several facts about (almost) complex structure on TTMs.

The starting, leftmost (doubly winding) $\Delta_v$ in fact corresponds to an almost complex UTM~\cite{Masuda:1999Uni}*{Thm.\;5.1}.
The sign change $v_4\to{-}v_4$ in the first step, with $\Delta_b$ unchanged, results in a $(\IC^*)^2$-equivariantly diffeomorphic TTM~\cite{Ishida:2013Top}*{Lemma 2.7(1)}, which still admits an $(S^1)^2$-invariant almost complex structure compatible with its canonical orientation by Corollary~\ref{C:acs}, since $N_-=2$. No such structure induces the omniorientation shown in the second diagram.
(Deleting the ray $(b_4,v_4)$ directly would result in $\deg[v_{35}]=2$ corresponding to $U_{v_{35}}\approx\mathbb{C}^2/\mathbb{Z}_2$, and so a topological toric {\em\/orbifold.})
The TTM corresponding to the third $(\Delta_b,\Delta_v)$-pair cannot admit any (almost) complex structure  (Thm.~\ref{T:even=acs}, above), consistent with the conjecture that the reversely oriented cone $v_{34}$ obstructs all almost complex structure~\cite{Berglund:2024zuz}. Finally, the generalized blow-down deleting $v_4$ turns this into the standard, ($(\CS)^2$-equivariantly) complex $\IP^2$.
The sequence in Figure~\ref{f:5star} may be shortened, by omitting the $v_4\to{-}v_4$ step:
\begin{equation}
\vC{\begin{tikzpicture}
  [thick, scale=.8, every node/.style={thick, inner sep=.5, outer sep=0}]
  \path[use as bounding box](-2.2,-2.5)--(9.9,1.5);
  \begin{scope}
  \node[circle, draw=blue, fill=white](1) at(1,0)   {\scriptsize$3$};
  \node[circle, draw=blue, fill=white](2) at(-1,1) {\scriptsize$1$};
  \node[circle, draw=blue, fill=white](3) at(0,-1)   {\scriptsize$2$};
  \node[circle, draw=blue, fill=white](4) at(1,1)   {\scriptsize$2$};
  \node[circle, draw=blue, fill=white](5) at(-2,-1)   {\scriptsize$1$};
  \draw[gray!50, thick, -stealth](0,0)--(1)node[black,below=5pt]{\fnS$v_1$};
  \draw[gray!50, thick, -stealth](0,0)--(2)node[black,left=5pt]{\fnS$v_2$};
  \draw[gray!50, thick, -stealth](0,0)--(3)node[black,right=5pt]{\fnS$v_3$};
  \draw[gray!50, thick, -stealth](0,0)--(4)node[black,left=5pt]{\fnS$v_4$};
  \draw[gray!50, thick, -stealth](0,0)--(5)node[black,above=5pt]{\fnS$v_5$};
  \draw[blue, thick, midarrow=stealth](1)--node[above=2pt]
      {\scriptsize$1$}(2);
  \draw[blue, thick, midarrow=stealth](2)--node[left=2mm, yshift=2mm]
      {\scriptsize$1$}(3);
  \draw[blue, thick, midarrow=stealth](3)--node[right=-4pt, yshift=-4mm]
      {\scriptsize$1$}(4);
  \draw[blue, thick, midarrow=stealth](4)--node[below=4pt, xshift=-7mm]
      {\scriptsize$1$}(5);
  \draw[blue, thick, midarrow=stealth](5)--node[below=4pt, xshift=-2mm]
      {\scriptsize$1$}(1);
  \filldraw[fill=white, thick](0,0)circle(.5mm);
  \path(-.5,-1.9)node{\parbox{3cm}{\centering\scriptsize%
      $(S^1)^2$-equivariantly\\[-2pt] almost complex$~$}};
  \draw[very thick, densely dashed, ->](1.4,0)--node[above=2pt]
      {\scS$\Ht{\,v_5\,}$}++(1.9,0);
  \end{scope}
  \begin{scope}[xshift=45mm]
  \node[circle, draw=blue, fill=white](1) at(1,0)   {\scriptsize$2$};
  \node[circle, draw=blue, fill=white](2) at(-1,1) {\scriptsize$1$};
  \node[circle, draw=blue, fill=white](3) at(0,-1)   {\scriptsize$2$};
  \node[circle, draw=blue, fill=white](4) at(1,1)   {\scriptsize$1$};
  \draw[gray!50, thick, -stealth](0,0)--(1)node[black,below=5pt]{\fnS$v_1$};
  \draw[gray!50, thick, -stealth](0,0)--(2)node[black,left=5pt]{\fnS$v_2$};
  \draw[gray!50, thick, -stealth](0,0)--(3)node[black,right=5pt]{\fnS$v_3$};
  \draw[gray!50, thick, -stealth](0,0)--(4)node[black,left=5pt]{\fnS$v_4$};
  \draw[blue, thick, midarrow=stealth](1)--node[above=2pt]
      {\scriptsize$1$}(2);
  \draw[blue, thick, midarrow=stealth](2)--node[left=2mm, yshift=2mm]
      {\scriptsize$1$}(3);
  \draw[blue, thick, midarrow=stealth](3)--node[below=2mm]
      {\scriptsize$1$}(4);
  \draw[Rouge, thick, midarrow=stealth](4)--node[right=3pt]
      {\scriptsize$-1$}(1);
  \filldraw[fill=white, thick](0,0)circle(.5mm);
  \path(0,-1.9)node{\parbox[t]{22mm}{\centering\scriptsize%
      not\\[-2pt] almost complex}};
  \draw[very thick, densely dashed, ->](1.5,0)--node[above=2pt]
      {\scS$\Ht{\,v_4\,}$}++(1,0);
  \end{scope}
  \begin{scope}[xshift=83mm]
  \node[circle, draw=blue, fill=white](1) at(1,0)   {\scriptsize$1$};
  \node[circle, draw=blue, fill=white](2) at(-1,1) {\scriptsize$1$};
  \node[circle, draw=blue, fill=white](3) at(0,-1)   {\scriptsize$1$};
  \draw[gray!50, thick, -stealth](0,0)--(1)node[black,below=5pt]{\fnS$v_1$};
  \draw[gray!50, thick, -stealth](0,0)--(2)node[black,left=5pt]{\fnS$v_2$};
  \draw[gray!50, thick, -stealth](0,0)--(3)node[black,right=5pt]{\fnS$v_3$};
  \draw[blue, thick, midarrow=stealth](1)--node[above=2pt]
      {\scriptsize$1$}(2);
  \draw[blue, thick, midarrow=stealth](2)--node[left=2mm, yshift=2mm]
      {\scriptsize$1$}(3);
  \draw[blue, thick, midarrow=stealth](3)--node[below right=2pt]
      {\scriptsize$1$}(1);
  \path(0,-1.9)node{\parbox{3cm}{\centering\scriptsize%
      $(\CS)^2$-equivariantly\\[-2pt] complex, $\IP^2$}};
  \filldraw[fill=white, thick](0,0)circle(.5mm);
  \end{scope}
\end{tikzpicture}}
\end{equation}

\section{An alternative proof of Theorem~\ref{thm-v-fan-classification}}

\begin{definition}
    We define a group $G$ generated by $\{x_{m}:m\in\Z\}$ together with the following relations:
    \begin{align*}
        x_{m}x_1 x_{n}=x_{m-1}x_{n-1},\quad\quad x_{m}x_{-1} x_{n}=x_{m+1}x_{n+1}
    \end{align*}
\end{definition}

\begin{lemma}
    The group $G$ is isomorphic to $\mathrm{PSL}_{2}(\Z)$.
\end{lemma}
\begin{proof}
    First note that $\mathrm{PSL}_{2}(\Z)$ has a presentation
    \begin{align*}
        \mathrm{PSL}_{2}(\Z)=\left\langle S,T\ |\ S^2=1,\ (TS)^3=1 \right\rangle
    \end{align*}
    where $S=\begin{pmatrix}
        0 & -1 \\ 1 & 0
    \end{pmatrix}$ and $T=\begin{pmatrix}
        1 & 1 \\ 0 & 1
    \end{pmatrix}$. Define $\Phi: G\rightarrow \mathrm{PSL}_{2}(\Z)$ by
    \begin{align*}
        \Phi(x_m) = \begin{pmatrix}
            m & -1 \\ 1 & 0
        \end{pmatrix}.
    \end{align*}
    It is a straightforward computation to check that $\Phi$ is compatible with the relations on $G$. Therefore $\Phi$ is a well-defined group homomorphism. Now we construct $\Psi: \mathrm{PSL}_{2}(\Z)\rightarrow G$ by $\Psi(S)=x_0$ and $\Psi(T)=x_1 x_0$. To check $\Psi$ is compatible with the relations on $\mathrm{PSL}_{2}(\Z)$, it suffices to check
    \begin{align*}
        x_0^2=1,\quad\quad (x_1 x_0^2)^3 = 1
    \end{align*}
    where the second relation is equivalent to $x_1^3=1$. To see this, note that by the defining relations on $G$ we have $x_0 x_1 x_1 = x_{-1} x_0$, therefore $x_{-1}=x_0 x_1^2 x_0^{-1}$. Now substitute it into $x_{-1}x_{-1}x_0=x_0 x_1$, we get $x_0 x_1^4=x_0 x_1$, therefore $x_1^3 = 1$. Finally use the relation $x_1 x_1 x_1 = x_0 x_0$ we get $x_0^2=1$. Therefore $\Psi$ is also well-defined.

    Then we check $\Phi\circ\Psi = \operatorname{id}_{\mathrm{PSL}_{2}(\Z)}$. It suffices to check on the generators $S$ and $T$. We have
    \begin{align*}
        \Phi\circ\Psi(S) = \Phi(x_0) = \begin{pmatrix}
            0 & -1 \\ 1 & 0
        \end{pmatrix}= S
    \end{align*}
    and
    \begin{align*}
        \Phi\circ\Psi(T) = \Phi(x_1 x_0) = \Phi(x_1)\Phi(x_0) = \begin{pmatrix}
            -1 & -1 \\ 0 & -1
        \end{pmatrix}=T
    \end{align*}
    (Note that we are working in $\mathrm{PSL}_{2}(\Z)$.) 

    Finally we check $\Psi\circ\Phi = \operatorname{id}_G$. Again, it suffices to check on $x_n$ for all $n\in\Z$. It is easy to show that $\Phi(x_n) = \begin{pmatrix}
        n & -1 \\ 1 & 0
    \end{pmatrix} = T^n S$. Therefore $\Psi\circ\Phi(x_n) = \Psi(T)^n\Psi(S)=(x_1 x_0)^n x_0$. Now by the relation $x_1 x_1 x_{n+1} = x_0 x_n$ (therefore $x_{n+1} = x_1 x_0 x_n$ since $x_1^3=1$), it is straighforward to prove $(x_1 x_0)^n x_0 = x_n$ by induction. 
\end{proof}

Let $(c_1, \dots, c_n)$ be a list of integers (not necessarily self-intersection numbers on a TTM). Using the displayed matrix representatives of $\Phi(x_k)$ in $\mathrm{SL}_2(\Z)$, we define
\begin{align*}
    M(c_1,c_2, \dots, c_n):=\Phi(x_{c_1})\cdot \Phi(x_{c_2})\cdots\Phi(x_{c_n})
\end{align*}

\smallskip

\begin{lemma}
    Let $n,m\geq3$. Two cycles $(c_1, \dots, c_n)$ and $(d_1, \dots, d_m)$ can be related by a finite sequence of the four operations above, keeping at least three entries throughout, if and only if $M(c_1, \dots, c_n)$ and $M(d_1,\dots, d_m)$ are conjugate in $\mathrm{PSL}_{2}(\Z)$.
\end{lemma}
\begin{proof}
    Note that $(c_1, c_2, \dots, c_n)$ and $(c_n, c_1, \dots, c_{n-1})$ are considered as the same cycle. However the matrix $M$ in $\mathrm{PSL}_{2}(\Z)$ depends on $(c_1, c_2, \dots, c_n)$ as a tuple of numbers (i.e., depends on a base point on the circle). Nevertheless it is easy to see that the $M$-matrices of any two such choices differ by a conjugation.
    Each operation preserves the product in $\mathrm{PSL}_2(\Z)$ if we start at the first affected entry.

    Conversely, the monoid of words with the defining relations of $G$ and $x_1^3=1$ is $G$ itself. Indeed, $x_0^2=x_1^3=1$ and $x_1^2x_{k+1}=x_0x_k$ give $x_k=(x_1x_0)^kx_0$ for all $k\in\Z$, so every generator is invertible. The extra relation holds in $G$ by the preceding lemma.
    Thus words equal in $G$ are related by the four operations and insertions or deletions of $x_1^3$. On cycles we realize the latter by
    \[
        x_m x_1^3 x_n\leftrightarrow x_{m-1}x_0x_1x_n
        \leftrightarrow x_{m-1}x_{-1}x_{n-1}\leftrightarrow x_mx_n.
    \]
    First insert a marked block $x_1^3$ at the cut of the cycle. Perform the replacements on its complement, using the end letters of the block as neighbors when needed. The displayed moves restore both neighbors and leave at least three letters even when the complement is empty. Remove the marked block at the end.

    Finally, if $V=g^{-1}Ug$ in $G$, choose words $H,K$ representing $g,g^{-1}$. Pass from $U$ to $UHK$, rotate to $KUH$, and pass to $V$ by the equality case.
\end{proof}

\smallskip

\begin{theorem}
    Let $X$ be a topological toric surface. Denote the vectors in the $v$-fan by $v_1, \dots, v_n$ and the corresponding characteristic submanifolds and their self-intersection numbers by $D_i$ and $c_i$ respectively. Let $N_-$ be the number of negative fixed-point signs. Then we have
    \begin{align*}
        M(c_1, \dots, c_n) = (-1)^{n+N_-} I
    \end{align*}
    in $\mathrm{SL}_2(\Z)$. In particular it is equal to $I$ in $\mathrm{PSL}_2(\Z)$.
\end{theorem}
\begin{proof}
    Put $a_i=\det(v_i,v_{i+1})$ with indices taken modulo $n$. By \eqref{eq-surface-intersection-relation},
    \begin{align*}
        a_{i-1}v_{i-1}+c_i v_i+a_i v_{i+1}=0.
    \end{align*}
    Define $B_i=(v_i,a_{i-1}v_{i-1})$. Then $\det B_i=-1$ and
    \begin{align*}
        B_i \cdot \Phi(x_{c_i}) &= \left( v_i, a_{i-1}v_{i-1}\right)\cdot \begin{pmatrix}
            c_i & -1 \\ 1 & 0
        \end{pmatrix} \\
        &= (c_i v_i +a_{i-1}v_{i-1}, -v_{i}) \\
        &= (-a_i v_{i+1}, -v_{i})=-a_i B_{i+1}.
    \end{align*}
    Therefore we have
    \begin{align*}
        B_1 \Phi(x_{c_1}) \cdots \Phi(x_{c_n}) = (-1)^n\Bigl(\prod_i a_i\Bigr)B_{n+1} = (-1)^{n+N_-} B_1,
    \end{align*}
    and cancellation of $B_1$ gives the result.
\end{proof}

Since $M(-1,-1,-1)=I$, the preceding theorem and lemma reduce the self-intersection cycle to $(-1,-1,-1)$. By Proposition~\ref{prop-blowup-intersections}, an insertion of self-intersection $d=\pm1$ between $u,v$ is realized by $u-d\det(u,v)v$, and Corollary~\ref{cor-blow-downable} allows each deletion. The three-ray case of Theorem~\ref{thm-v-fan-classification} now gives the standard fan.

\section{A Transpolar pair of TTMs}
\label{a:tP-TTM}
\begin{figure}[htb]
\centering
\begin{tikzpicture}
 [thick, scale=.8, every node/.style={thick, inner sep=.5, outer sep=0}]
  \path[use as bounding box](-1.5,-11.2)--(9.5,1.5);
  \foreach\x in{-1,...,2}\foreach\y in{-1,...,1}
   \fill[gray](\x,\y)circle(.3mm);
  \draw[blue](1,0)--(-1,1)--(0,-1)--(1,-1)--(2,-1)--cycle;
  \draw[-stealth](0,0)--(1,0)node[above=2pt]{\scS$b_1$};
   \fill(1,0)circle(.5mm);
  \draw[-stealth](0,0)--(-1,1)node[left=2pt]{\scS$b_2$};
   \fill(-1,1)circle(.5mm);
  \draw[-stealth](0,0)--(0,-1)node[left=2pt]{\scS$b_3$};
   \fill(0,-1)circle(.5mm);
  \draw[-stealth](0,0)--(1/2,-1)node[below=2pt]{\scS$b_4$};
   \fill(1/2,-1)circle(.5mm);
  \draw[-stealth](0,0)--(1,-1)node[below=2pt]{\scS$b_5$};
   \fill(1,-1)circle(.5mm);
  \draw[-stealth](0,0)--(3/2,-1)node[below=2pt]{\scS$b_6$};
   \fill(3/2,-1)circle(.5mm);
  \draw[-stealth](0,0)--(2,-1)node[below=2pt]{\scS$b_7$};
   \fill(2,-1)circle(.5mm);
  \filldraw[fill=white](0,0)circle(.5mm);
  \draw[gray!75, line width=2pt, densely dotted, stealth-stealth]
      (-.5,-.7)to[out=-130, in=130]node[right=1mm, yshift=10pt]
      {\small transpolar}++(0,-2.9);
  \begin{scope}[xshift=7cm]
  \node[circle, draw=blue, fill=white](1) at(1,0)   {\scriptsize$5$};
  \node[circle, draw=blue, fill=white](2) at(-2,1) {\scriptsize$1$};
  \node[circle, draw=blue, fill=white](3) at(1,-1)   {\scriptsize$2$};
  \node[circle, draw=blue, fill=white](4) at(0,1)   {\scriptsize$2$};
  \node[circle, draw=blue, fill=white](5) at(-1,-1)   {\scriptsize$2$};
  \node[circle, draw=blue, fill=white](6) at(2,1)   {\scriptsize$2$};
  \node[circle, draw=blue, fill=white](7) at(-3,-1)   {\scriptsize$1$};
  \draw[gray!50, thick, -stealth](0,0)--(1)node[black,right=5pt]{\fnS$v_1$};
  \draw[gray!50, thick, -stealth](0,0)--(2)node[black,left=5pt]{\fnS$v_2$};
  \draw[gray!50, thick, -stealth](0,0)--(3)node[black,right=5pt]{\fnS$v_3$};
  \draw[gray!50, thick, -stealth](0,0)--(4)node[black,left=5pt]{\fnS$v_4$};
  \draw[gray!50, thick, -stealth](0,0)--(5)node[black,right=5pt]{\fnS$v_5$};
  \draw[gray!50, thick, -stealth](0,0)--(6)node[black,left=5pt]{\fnS$v_6$};
  \draw[gray!50, thick, -stealth](0,0)--(7)node[black,above=5pt]{\fnS$v_7$};
  \draw[blue, thick, midarrow=stealth](1)--node[above=2mm, xshift=-3mm]
      {\scriptsize$1$}(2);
  \draw[blue, thick, midarrow=stealth](2)--node[left=5mm, yshift=4pt]
      {\scriptsize$1$}(3);
  \draw[blue, thick, midarrow=stealth](3)--node[right=-2mm, yshift=5mm]
      {\scriptsize$1$}(4);
  \draw[blue, thick, midarrow=stealth](4)--node[above=4mm, xshift=4pt]
      {\scriptsize$1$}(5);
  \draw[blue, thick, midarrow=stealth](5)--node[right=-6mm, yshift=-5mm]
      {\scriptsize$1$}(6);
  \draw[blue, thick, midarrow=stealth](6)--node[below=4pt, xshift=-10mm]
      {\scriptsize$1$}(7);
  \draw[blue, thick, midarrow=stealth](7)--node[below=5pt, xshift=-5mm]
      {\scriptsize$1$}(1);
  \filldraw[fill=white, thick](0,0)circle(.5mm);
    \draw[gray!75, line width=2pt, densely dotted, stealth-stealth]
      (.2,-.7)to[out=-80, in=80]node[right=1mm, yshift=6mm]
      {\small transpolar}++(0,-3.6);
  \end{scope}
  \begin{scope}[yshift=-4cm]
  \foreach\x in{-1,...,2}\foreach\y in{-1,...,1}
   \fill[gray](\x,\y)circle(.3mm);
  \draw[blue, thick, midarrow=stealth](-1,-1)--(-1,-2); 
  \draw[blue, thick, midarrow=stealth](-1,-2)--(2,1); 
  \draw[blue, thick, midarrow=stealth](2,1)--(0,1); 
  \draw[blue, thick, midarrow=stealth](0,1)--(-1,-1);
  \fill(-1,-1)circle(.5mm)node[left]{\tiny$b_{71}^\triangledown$};
  \fill(-1,-2)circle(.5mm)node[left]{\tiny$b_{12}^\triangledown$};
  \fill( 2, 1)circle(.5mm)node[above=1mm]{\tiny$b_{23}^\triangledown$};
  \filldraw[fill=white, thin]( 0, 1)circle(1.6mm)%
      node[above=1mm, xshift=-1mm, rotate=30]
      {\tiny$b_{34}^\triangledown{=}b_{45}^\triangledown{=}
                   b_{56}^\triangledown{=}b_{67}^\triangledown$};
  \filldraw[fill=white, thin]( 0, 1)circle(1.2mm);
  \filldraw[fill=white, thin]( 0, 1)circle(.8mm);
  \fill( 0, 1)circle(.5mm);
  \draw[-stealth](0,0)--(-1,-1);
  \draw[-stealth](0,0)--(-1,-2);
  \draw[-stealth](0,0)--( 2, 1);
  \draw[-stealth](0,0)--( 0, 1);
  \path(-1,-1.5)node[left]{\scriptsize$b_1^\triangledown$};
  \path(-45:.9)node{\scriptsize$b_2^\triangledown$};
  \path( 1, 1.05)node[above]{\scriptsize$b_3^\triangledown$};
  \path(-.5, .1)node[left]{\scriptsize$b_7^\triangledown$};
  \filldraw[fill=white](0,0)circle(.5mm);
  \end{scope}
  \begin{scope}[xshift=7cm, yshift=-6cm]
  \draw[densely dotted, -stealth](-2.8,-2.8)--(2.8,2.8);
  \draw[densely dotted, -stealth]( 0,-5.3)--(0,4.3);
   \begin{scope}[every node/.style={circle, thick, draw=blue, fill=white,
                 inner sep=0, outer sep=0}]
  \node[circle, draw=blue, fill=white](1) at(-1, 4){\scriptsize$-1$};
  \node[circle, draw=blue, fill=white](2) at(-1,-3){\scriptsize$-1$};
  \node[circle, draw=blue, fill=white](3) at( 2, 3){\scriptsize$-1$};
  \node[circle, draw=blue, fill=white](4) at(-2,-1){\scriptsize$-1$};
  \node[circle, draw=blue, fill=white](5) at( 2,-1){\scriptsize$-1$};
  \node[circle, draw=blue, fill=white](6) at(-2, 3){\scriptsize$-1$};
  \node[circle, draw=blue, fill=white](7) at( 2,-5){\scriptsize$-1$};
   \end{scope}
  \draw[gray!50, thick, -stealth](0,0)--(1)node[black,right=7pt]
      {\fnS$v_{71}^\triangledown$};
  \draw[gray!50, thick, -stealth](0,0)--(2)node[black,left=7pt]
      {\fnS$v_{12}$};
  \draw[gray!50, thick, -stealth](0,0)--(3)node[black,above right=6pt]
      {\fnS$v_{23}^\triangledown$};
  \draw[gray!50, thick, -stealth](0,0)--(4)node[black,left=7pt]
      {\fnS$v_{34}^\triangledown$};
  \draw[gray!50, thick, -stealth](0,0)--(5)node[black,below right=6pt]
      {\fnS$v_{45}^\triangledown$};
  \draw[gray!50, thick, -stealth](0,0)--(6)node[black,left=7pt]
      {\fnS$v_{56}^\triangledown$};
  \draw[gray!50, thick, -stealth](0,0)--(7)node[black,above right=6pt]
      {\fnS$v_{67}^\triangledown$};
  \draw[blue, thick, midarrow=stealth](1)--(2);
  \draw[blue, thick, midarrow=stealth](2)--(3);
  \draw[blue, thick, midarrow=stealth](3)--(4);
  \draw[blue, thick, midarrow=stealth](4)--(5);
  \draw[blue, thick, midarrow=stealth](5)--(6);
  \draw[blue, thick, midarrow=stealth](6)--(7);
  \draw[blue, thick, midarrow=stealth](7)--(1);
   \begin{scope}[every node/.style={circle, semithick, draw=blue, 
                 fill=white, inner sep=0, outer sep=0}]
  \node(*) at(-1, 3){\scriptsize$\star$};
  \node[double](*) at(-1, 2){\scriptsize$\star$};
  \node[double](*) at(-1, 1){\scriptsize$\star$};
  \node[double](*) at(-1, 0){\scriptsize$\star$};
  \node[double](*) at(-1, -1){\scriptsize$\star$};
  \node(*) at(-1, -2){\scriptsize$\star$};
   \filldraw[fill=white, draw=blue, semithick]( 0,-1)circle(2mm);
  \node[double](*) at( 0,-1){\scriptsize$\star$};
  \node(*) at( 1, 1){\scriptsize$\star$};
  \node(*) at( 1, 2){\scriptsize$\star$};
   \filldraw[fill=white, draw=blue, semithick]( 0, 1)circle(2mm);
  \node[double](*) at( 0, 1){\scriptsize$\star$};
  \node(*) at( 1,-1){\scriptsize$\star$};
  \node(*) at( 1, 0){\scriptsize$\star$};
  \node(*) at( 1,-3){\scriptsize$\star$};
  \node(*) at( 1,-2){\scriptsize$\star$};
   \end{scope}
  \filldraw[fill=white, thick](0,0)circle(.5mm);
  \end{scope}
  \begin{scope}[yshift=-6cm]
  \path(0,-.5)node[below]
   {$\begin{array}{r@{~}l}
      (b,v)^\triangledown_{12}&=\big(\pM{-1\\-2},\pM{-1\\-2}\big)\\[2pt]
      (b,v)^\triangledown_{23}&=\big(\pM{ 2\\ 1},\pM{ 2\\ 1}\big)\\[2pt]
      (b,v)^\triangledown_{23}&=\big(\pM{ 0\\ 1},\pM{-2\\~~1}\big)\\[2pt]
      (b,v)^\triangledown_{23}&=\big(\pM{ 0\\ 1},\pM{~~2\\-3}\big)\\[2pt]
      (b,v)^\triangledown_{23}&=\big(\pM{ 0\\ 1},\pM{-2\\~~5}\big)\\[2pt]
      (b,v)^\triangledown_{23}&=\big(\pM{ 0\\ 1},\pM{~~2\\-7}\big)\\[2pt]
      (b,v)^\triangledown_{23}&=\big(\pM{-1\\-1},\pM{ 1\\ 5}\big)
     \end{array}$};
  \path(6,-4)node{\fnS$\star={-}2$};
  \end{scope}
\end{tikzpicture}
\caption{Top: a $w\,{=}\,3$-winding topological fan, $(\Delta_b,\Delta_v)$, and its transpolar topological fan, $(\Delta^{\!\triangledown}_b,\Delta^{\!\triangledown}_v)$, underneath}
 \label{f:Td=3}
\end{figure}
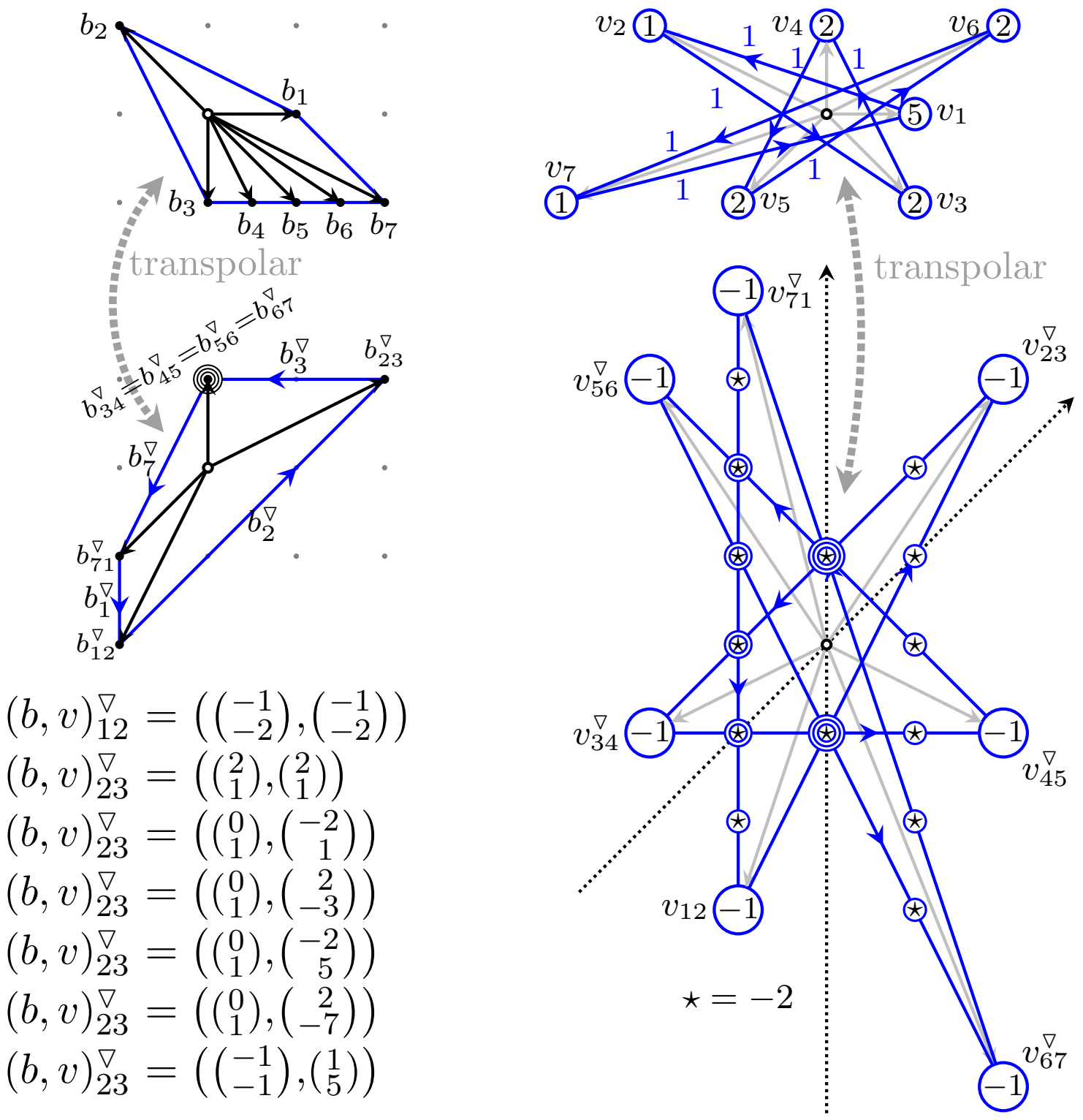

We include an example of a TTM with $\mathrm{Td}\,{=}\,3$ encoded by the 
$w\,{=}\,3$-winding topological fan, $(\Delta_b,\Delta_v)$, depicted in Figure~\ref{f:Td=3}\:(top): $\Delta_b$ has been selected so it is convex, at the expense of its 1-cones $b_4,b_6$ not being integral (lattice-vectors). Since $b_i\,{\not\equiv}\,v_i\pmod2$ for $i=4,5,6,7$, the so-encoded TTM is not nice, but is $(S^1)^2$-equivariantly almost complex~\cite{Masuda:1999Uni}*{Thm.\;5.1}.

The transpolar images, $(\Delta^{\!\triangledown}_b,\Delta^{\!\triangledown}_v)$, are shown in Figure~\ref{f:Td=3}, underneath 
$(\Delta_b,\Delta_v)$; $\Delta^{\!\triangledown}_b$ is seen to be an ordinary fan, spanned by an ordinary (moreover convex) polytope, which is indeed the standard polar of the polytope spanning $\Delta_b$.
To save some space, $\Delta^{\!\triangledown}_v$ is depicted upon a 
$\mathrm{GL}(2,\mathbb{Z})$ (skewing) transformation indicated by the (dotted) slanted axis. The $\star$-labeled points denote self-intersection $-2$, and multiple encircling counts multiplicity. All edges denote mutual intersection numbers of $-1$. The topological fan $(\Delta^{\!\triangledown}_b,\Delta^{\!\triangledown}_v)$ is also $w\,{=}\,3$-winded, in fact turns out to be nice,
 $b_{i,i+1}^\triangledown\equiv v_{i,i+1}^\triangledown \pmod2$,
and also encodes a TTM with $\mathrm{Td}=3$, which admits an $(S^1)^2$-equivariant almost complex structure~\cite{Masuda:1999Uni}*{Thm.\;5.1}.

\end{appendix}

\bibliography{Refs.bib}

\end{document}